%% file: preprint.tex
\documentclass[11pt]{article}
\usepackage[margin=1in]{geometry}
\input{macros}
\hypersetup{hidelinks,pdftitle={Replication design, identification and minimax estimation of nonlinear latent covariance},pdfauthor={Shinichiro Shirota}}
\newcommand{\suppsectionlink}[1]{\hyperlink{proof.#1}{S#1}}
\newcommand{\proofanchor}[1]{\hypertarget{proof.#1}{}}
\newcommand{\mainlink}[1]{\hyperlink{main.start}{#1}}
\title{\titletext}
\author{Shinichiro Shirota\\{\small Graduate School of Social Data Science, Hitotsubashi University}\\{\small 2-1 Naka, Kunitachi, Tokyo 186-8601, Japan}}
\date{}
\begin{document}
\maketitle
\input{abstract_journal}
\noindent\textbf{Keywords.} Adaptive estimation, Bernoulli observations, functional data, identification, minimax risk, replication design, spectral projection.

\noindent\textbf{2020 Mathematics Subject Classification.} Primary 62G05. Secondary 62G20.
\hypertarget{main.start}{}
\input{body}

\input{references}
\clearpage
\section*{Supplementary proofs}
\setcounter{section}{0}\setcounter{equation}{0}
\renewcommand{\thesection}{S\arabic{section}}
\renewcommand{\theHsection}{supp.\arabic{section}}
\renewcommand{\theHequation}{supp.\arabic{equation}}
\input{proofs}
\end{document}

%% file: macros.tex
\usepackage[T1]{fontenc}
\usepackage{lmodern,amsmath,amssymb,amsthm,booktabs,natbib,hyperref}

\newtheorem{theorem}{Theorem}[section]
\newtheorem{lemma}[theorem]{Lemma}

\newtheorem{corollary}[theorem]{Corollary}
\theoremstyle{remark}
\newcommand{\E}{\mathbb E}
\newcommand{\Prb}{\mathbb P}
\newcommand{\G}{\mathcal G}
\newcommand{\HS}{\mathrm{HS}}
\newcommand{\op}{\mathrm{op}}
\newcommand{\KL}{\mathrm{KL}}
\newcommand{\N}{\mathbb N_0}
\newcommand{\ind}{\mathbf 1}
\newcommand{\norm}[1]{\left\|#1\right\|}
\newcommand{\inner}[2]{\langle #1,#2\rangle}

\newcommand{\Var}{\operatorname{Var}}

\newcommand{\Id}{\mathrm{Id}}
\newcommand{\argmin}{\operatorname*{arg\,min}}
\newcommand{\titletext}{Replication design, identification and minimax estimation of nonlinear latent covariance}

%% file: abstract_journal.tex
\begin{abstract}
Two populations can share the mean profile of a nonlinear feature of their latent trajectories yet differ in its temporal covariance. For a power $p(t)^d$ of a latent response probability, the off-diagonal covariance is identifiable precisely when two disjoint groups of visits can each supply at least $d$ binary trials. At the minimum budget of $2d$ trials per subject, the groups form a partition into equal totals. Failure can persist for smooth paths subject to finitely many derivative bounds. At this minimum budget, for identifiable designs, a bound on an increment moment yields minimax polynomial exponents for fixed-point covariance and leading spectral projections. The two targets can have different effective dimensions: integrating a high-order moment kernel on one side reduces the variance cost of estimating its action on an eigenspace. We obtain matching projection bounds in several regimes and explicit upper logarithmic factors elsewhere, with matching claims restricted to the range of boundary gaps covered by the lower construction. Comparisons on intersections of smoothing sets yield adaptation, up to logarithmic factors, to unknown moment order and smoothness.
\end{abstract}

%% file: body.tex
\section{Introduction}
Two populations of ecological communities can share the same mean function for a species' squared relative abundance and differ in the covariance of that quantity across times. Temporal changes in assemblage composition and diversity have motivated analyses of trends in abundance and richness \citep{gotelli} and of multivariate change in short community time series \citep{buckley}. As an illustration, consider a focal species with relative abundance $p(t)$ in a randomly chosen community. Under independent draws conditional on the composition, $p(t)^2$ is the probability that both draws belong to that species. It is one contribution to Simpson concentration, the sum of squared relative abundances over all species. The covariance of $p(s)^2$ and $p(t)^2$ across communities measures the association between deviations from the population mean at those two times. Its leading eigenspace summarizes the temporal patterns that account for most of the between-community variation. These questions also arise for distributions observed over time. Whereas \citet{zm} study principal components of distribution-valued processes via Wasserstein transports, we study the covariance of a specified scalar feature.

For the power $p(t)^d$, within-visit replication measures the probability of $d$ successes at a common time, while visits at different times carry information about dependence within a subject. With a fixed number of trials, these sources of information need not be interchangeable. Consider six trials and the covariance of $p(t)^3$. The allocation $(3,2,1)$ can assign the first visit to one time argument and the two remaining visits to the other. With $(2,2,2)$ every group of whole visits has even size. The first design identifies the covariance and the second admits distinct smooth process laws with identical observations. With many draws at each visit, the within-visit fraction of successes estimates the latent probability and hence its powers. We study the sparse regime in which each subject supplies only a few trials. Our experiment isolates this allocation problem by holding the per-subject budget fixed as the number of subjects increases.

Sparse longitudinal models for binary responses can recover latent structure by specifying a Gaussian process and a link \citep{hmy}. Sparse event times can themselves carry information about random intensities \citep{wmz}. Here visit times are exogenous and the latent probability law is nonparametric. Our first result gives the exact identification condition at the smallest possible budget of $2d$ trials: some subset of visits must account for exactly $d$ trials. For any fixed budget the criterion is that two disjoint sets of visits each carry at least $d$ trials. The sufficiency argument restricts the joint all-success probability to two time arguments. Necessity uses moment matching, familiar from binomial mixtures \citep{vinayak2019}, but here the alternatives must agree for every response pattern across visits while differing in temporal covariance. They also separate leading projections for the range of positive boundary gaps in Theorem~\ref{thm:id}.

Once the target is identified, estimating a covariance at fixed arguments poses a different smoothing problem from recovering a whole surface in integrated loss. In the independent-design Theorem~2 of \citet{cly2026}, a tensor smoothing spline estimates the covariance in integrated squared loss under Sobolev, fourth-moment and mean-estimation conditions. Their Corollary~1 concerns simple eigenfunctions. In our experiment the two-time target is a restriction of a higher-order moment to repeated arguments, and an integrated error bound on the full time cube gives no pointwise control on that set. For the estimator of \citet{gkp2025}, Theorem~3 of the author version \citep{gkp2024} bounds off-diagonal error in probability under their observation-design and bandwidth-grid conditions, a local second-moment scaling law and a uniform fourth-moment bound. Its bandwidth depends on sampling density and the smaller of two local regularities. We assume only an upper bound of order $|t-s|^{k\beta}$ on the $k$th absolute increment moment.

Our second result gives the effective dimensions for fixed-point covariance and the leading spectral projection. With $J$ independently sampled visit times, they are, respectively,
\begin{equation}\label{eq:dimensions}
 c_0=\max\{1,J/k\},\qquad c_1=\max\{1,(J-1)/k\}.
\end{equation}
The squared-risk exponents are $\alpha_\nu=2\beta/(2\beta+c_\nu)$, $\nu=0,1$. Integrating one side of the moment kernel against a pilot eigenspace removes one evaluation from the variance bound. A single correction then suffices even when the fine-scale covariance estimate need not converge in operator norm. Theorems~1--2 of \citet{hall2006} give an $O_p(n^{-2/5})$ norm rate for an individual eigenfunction at a fixed isolated eigenvalue for sparse smooth curves. In the \href{https://arxiv.org/abs/2306.16091}{author version} of \citet{wpk2025}, Theorem~1 and Corollary~1 give eigen-element risks and bandwidths for isolated eigenvalues as the mean observation count increases. Theorem~1 and Corollary~1 of \citet{zhou2025} track spectral error across indices, sampling densities and eigengaps. Here the trial count is fixed, the feature is observed only through binary trials, and the loss concerns an entire leading cluster.

Our third result adapts to unknown $k$ and $\beta$ by applying the comparison principle of \citet{gl2011} to intersections of our smoothing sets. For robust aggregation, \citet{minsker2015} use a geometric median. We select a block mean minimizing its median distance to all block means, following the metric-space construction of \citet{hs2016}. The bounds specify the logarithmic factors paid by the procedure. Point adaptation in white noise \citep{lepski} and the constrained risk inequality of \citet{brownlow1996} motivate this comparison; the optimal logarithmic price for spectral projections remains open.

\section{Experiment and targets}\label{sec:model}
Fix a positive integer $d$ and consider the feature $p(t)^d$. Each of $n$ independent subjects is assigned $J$ visits, with $m_j$ binary trials at the $j$th visit. The replication design $\mathbf m=(m_1,\ldots,m_J)$ is known, fixed and common to all subjects, with positive integer counts totaling $2d$ except in the general-budget result at the end of Section~3. Holding this design common isolates the effect of allocating replication on identification and estimation rates. Let $p_i$ be an independent copy of a jointly measurable latent probability process $p$ on $[0,1]$. A realization of $t\mapsto p_i(t)$ is the subject's sample path. The actual times $T_{ij}$ are sampled independently and uniformly on $[0,1]$ for each subject and visit, independently of the processes. Given the trajectories and times,
\begin{equation}\label{eq:experiment}
 Y_{ijv}\sim\operatorname{Bernoulli}(p_i(T_{ij})),\qquad
 1\le j\le J,\quad 1\le v\le m_j,
\end{equation}
independently. This conditional Bernoulli formulation leaves the process law unrestricted apart from the conditions below; a linked latent Gaussian model is one approach to sparse longitudinal responses \citep{hmy}.

For $k\ge1$, $0<\beta\le1$ and $L_k>0$, let $\G(k,\beta,L_k)$ be the class of laws satisfying
\begin{equation}\label{eq:class}
 \E|p(t)-p(s)|^k\le L_k|t-s|^{k\beta},\qquad s,t\in[0,1].
\end{equation}
The index $k$ need not be an integer. Condition~\eqref{eq:class} bounds the size of increments averaged across subjects. For differentiable paths, $\E(\sup_t|p'(t)|)^k<\infty$ gives the bound with $\beta=1$ and a suitable $L_k$. It also allows abrupt changes in some regimes: for a step of size $\zeta_0$ at a uniform random time the increment moment is $|\zeta_0|^k|t-s|$, which meets the condition for $k\beta\le1$ with suitable radius. The case $k=2$ has the same increment bound as the regularity class in Section~3.1 of \citet{belhakem}. By comparison, Definition~1(H2) of \citet{gkp2024} specifies a local second-moment power law with a positive leading coefficient and controlled remainder. No lower scaling law is required here. All parameters specifying a class are fixed as $n\to\infty$. Bounds for one fixed class need not be uniform when $k$ approaches a critical value or $L_k$ diverges.

Define
\begin{equation}\label{eq:targets}
 \mu_d(t)=\E p(t)^d,\quad D_d(s,t)=\E[p(s)^dp(t)^d],\quad
 C_d=D_d-\mu_d\otimes\mu_d.
\end{equation}
The covariance operator on $L^2[0,1]$ is positive and trace class. Let $P_r$ be its leading rank-$r$ spectral projection. We impose only a boundary gap
\begin{equation}\label{eq:gap}
 \lambda_r(C_d)-\lambda_{r+1}(C_d)\ge\delta>0.
\end{equation}
The rank $r$ is fixed; the operator itself need not have rank $r$. The gap makes the leading subspace unique even if a repeated eigenvalue within it admits several orthonormal bases. The projection therefore specifies a unique target in cases where individual eigenfunctions are ambiguous. Write $\G_\delta^r$ for the class with this additional condition.

At fixed distinct interior points $s_0,t_0$, our minimax risks are
\begin{align}
 \mathcal R_0(n)&=\inf_{\widehat C}\sup_{\G}\E|\widehat C(s_0,t_0)-C_d(s_0,t_0)|^2,\label{eq:point-risk}\\
 \mathcal R_1(n)&=\inf_{\widehat P}\sup_{\G_\delta^r}\E\norm{\widehat P-P_r}_{\HS}^2.\label{eq:proj-risk}
\end{align}
Upper bounds below hold for every fixed positive gap on a nonempty class. Projection lower bounds are asserted for $0<\delta\le\delta_*$, where $\delta_*>0$ depends on the fixed class, rank and construction. Matching conclusions always use this common range. Constants in $\lesssim$ may depend on these fixed quantities and on $s_0,t_0$, but not on $n$.

\noindent\textit{Remark (missing visits).}
Interpret $J$ as the maximum scheduled number of visits and let $R_{ij}$ indicate that visit $j$ is recorded. Draw the masks $R_i$ independently across subjects from a common fixed law, independently of the latent processes and times, and generate the responses by~\eqref{eq:experiment} conditionally also on the masks. Dependence among entries of a mask is allowed. If $\pi=\Prb(R_i=\mathbf 1)>0$ is fixed, conditioning on a complete record recovers the original observation law. Conversely, independent masking is a parameter-free Markov kernel, so equal full laws give equal masked laws and the original testing lower bounds transfer. The complete count $M\sim\operatorname{Binomial}(n,\pi)$ exceeds $n\pi/2$ except with exponentially small probability. Applying the original procedures to complete subjects preserves both the known-regularity and adaptive upper bounds, including their logarithmic powers. Thus the identification criterion, the minimax exponents and their respective gap ranges are preserved, including the adaptive upper bounds of Theorem~\ref{thm:adapt}. Supplement~\suppsectionlink{11} gives the risk argument.

\section{Which replication designs identify the covariance?}
Let
\begin{equation}\label{eq:allocation}
 \mathcal A(\mathbf m)=\{A\subset\{1,\ldots,J\}:\ \sum_{j\in A}m_j=d\}.
\end{equation}
Every member is nonempty and proper. Identification means that equality of the law of the observations of one subject implies equality of the target over the specified class.

\begin{theorem}[Replication and identification]\label{thm:id}
For every fixed $d,k,\beta,L_k$ as in Section~\ref{sec:model}, the full off-diagonal functions $D_d$ and $C_d$ are identifiable if and only if $\mathcal A(\mathbf m)\ne\varnothing$. The same equivalence holds for $P_r$ on the class $\G_\delta^r$ for $0<\delta\le\delta_*$. If $\mathcal A(\mathbf m)=\varnothing$, two laws in the class have exactly the same observation distribution and different targets, and the corresponding uniform estimation risks are bounded below by a positive constant for all $n$. Smooth nonparametric restrictions do not remove this failure: nonidentifiable pairs can be chosen to have $C^\infty$ paths and to satisfy any prescribed finite-order smoothness ball after reducing their amplitudes. In contrast, $D_d(t,t)$, $\mu_d(t)$ and $C_d(t,t)$ are identifiable under every replication vector.
\end{theorem}

The design has full support, so the almost-everywhere identified all-success probability determines the continuous function
\begin{equation}\label{eq:F}
 F(t_1,\ldots,t_J)=\E\prod_{j=1}^Jp(t_j)^{m_j}.
\end{equation}
Continuity follows from~\eqref{eq:class} and boundedness (Supplement~\suppsectionlink{1}). For $A\in\mathcal A(\mathbf m)$, setting the coordinates in $A$ to $s$ and the rest to $t$ gives $D_d(s,t)$, even though repeated times have probability zero. For every design, setting all coordinates to $t$ gives $D_d(t,t)$. Separately, marginalize over the responses outside any $d$ selected trials. The all-success probability for those trials has its own continuous version; setting their visit times to $t$ gives $\mu_d(t)$. Centering thus identifies $C_d(t,t)$ for every design and the entire kernel for a valid allocation. Under~\eqref{eq:gap} the kernel uniquely determines $P_r$.

\noindent\textit{Alternatives for general $d$.}
When $\mathcal A(\mathbf m)$ is empty, we seek two laws that agree on every observed time and response pattern, differ in off-diagonal covariance and have distinct leading projections at a fixed positive boundary gap. We first construct the pair for rank one. Partition $[0,1]$ into four cells of width $h=1/4$. For cell $j$ put $g_j(t)=\phi((t-(j-1)h)/h)$, where $\phi(x)=1-|2x-1|$ on $[0,1]$ and is zero elsewhere. Let $Z,V$ be independent Rademacher signs and $R\sim\operatorname{Bernoulli}(\varepsilon)$ an independent activation indicator. Write $\nu_0$ for the uniform law on $[-1,1]$ and $L_d$ for the degree-$d$ Legendre polynomial with $L_d(1)=1$. Given $V$, draw independent heights $W_j$ with density $1+\rho\gamma_j V L_d(w)$ relative to $\nu_0$, independently of $(Z,R)$. Put
\[
 p_\gamma(t)=a_0+b_0Z+b_1 R\sum_{j=1}^4 W_jg_j(t),\qquad a_0=1/2 .
\]
The random constant $a_0+b_0Z$ supplies the baseline eigendirection. The positive scales $b_0,b_1$ satisfy $b_0+b_1\le1/2-\eta_0$ for some $\eta_0>0$, keeping $p_\gamma$ in $[\eta_0,1-\eta_0]$. Use $\gamma=(\xi+\omega,\xi-\omega,\xi+\omega,\xi-\omega)$ with $0<\omega<\xi$ and $0<\rho<1/(\xi+\omega)$, and swap its first two entries to obtain $\gamma'$. Since $|L_d|\le1$, both densities are positive. At fixed $h$, choosing $\varepsilon=c_*h^{k\beta}$ with small fixed $c_*>0$ meets~\eqref{eq:class} (Supplement~\suppsectionlink{6.1}). The swap preserves the uniform marginal law of every height. It changes cross-cell dependence, with opposite changes for cells 1 and 2 in their interactions with cells 3 and 4.

\noindent\textit{Equality of the observation laws.}
Moment matching for binomial mixtures uses orthogonality to low-degree polynomials \citep{vinayak2019}. Here the common sign couples the matched heights across time. Write $u_a=\int w^a\,d\nu_0$ and $\tau_d=\int w^d L_d(w)\,d\nu_0>0$. Since $\int w^a L_d(w)\,d\nu_0=0$ for $0\le a<d$,
\[
 \E(W_j^a\mid V)=u_a\quad(a<d),\qquad
 \E(W_j^d\mid V)=u_d+\rho\gamma_j V\tau_d .
\]
For a labeled response vector $y$, let $c(v)$ index the visit of trial $v$. Its conditional probability at times $\mathbf t$ is
\[
 \E\prod_{v=1}^{2d}\big\{1-y_v+(2y_v-1)p_\gamma(t_{c(v)})\big\}.
\]
Expand in the heights and integrate conditionally on $(Z,R,V)$. A monomial supplies one conditional moment per distinct cell. A single tilted moment contributes a term linear in $V$, even for a power above $d$, and its shift averages to zero. A surviving change uses tilted moments from a positive even number of distinct cells, each of degree at least $d$. The total degree is at most $2d$, so every trial must supply a height factor and the two degrees must be exactly $d,d$. All trials at a visit belong to the same cell. Such a term requires a subset of whole visits totaling $d$; without it the two conditional laws agree for every $y,\mathbf t$. The common time distribution then gives equality of the full observation laws.

\noindent\textit{Covariance and projection separation.}
Put $q_j=g_j^d$, $f_\gamma=\sum_j\gamma_jq_j$ and $K_d=\rho^2b_1^{2d}\tau_d^2$. The means and all within-cell products agree. For distinct cells $j,l$, multiplying the two conditional degree-$d$ shifts and averaging gives the covariance contribution $K_d\varepsilon\gamma_j\gamma_l q_j(s)q_l(t)$. In particular, the difference at peaks 1 and 3 is $2\omega(\xi+\omega)K_d\varepsilon>0$. Summing over distinct cells gives the operator identity of Supplement~\suppsectionlink{6.3},
\[
 C_\gamma=C_{\rm common}+K_d\varepsilon
 \left(f_\gamma\otimes f_\gamma-\sum_j\gamma_j^2q_j\otimes q_j\right).
\]
Let $\ind$ denote the unit constant function, $P_0=\ind\otimes\ind$, and $C_0=\lambda_0P_0$ the inactive covariance, with $\lambda_0=\Var((a_0+b_0 Z)^d)>0$. Write $E_\gamma=C_\gamma-C_0$, $E_{\gamma'}=C_{\gamma'}-C_0$, $\Delta_C=E_\gamma-E_{\gamma'}$ and $\Delta f=f_\gamma-f_{\gamma'}$. Since $\int q_j=hI_d$ with $I_d=\int_0^1\phi^d$, the paired swap gives
\[
 \Delta_C\ind=K_d\varepsilon\xi I_d(1-2h)\Delta f,\qquad
 \Delta f=2\omega(q_1-q_2)\perp\ind .
\]
Thus the covariance difference has a nonzero component from the baseline direction into its orthogonal complement. For $P_0^\perp=\Id-P_0$ the leading projector difference is
\[
 P_\gamma-P_{\gamma'}=\lambda_0^{-1}
 (P_0^\perp \Delta_C P_0+P_0 \Delta_C P_0^\perp)+E .
\]
The linear term has Hilbert--Schmidt norm at least $c\varepsilon\norm{\Delta f}_2$. The difference remainder satisfies $\norm E_{\HS}\le C\max(\norm{E_\gamma}_{\op},\norm{E_{\gamma'}}_{\op})\norm{\Delta_C}_{\HS}\le C'\varepsilon^2\norm{\Delta f}_2$ by Supplement~\suppsectionlink{6.3}. For small fixed $\varepsilon>0$ the projections differ and each gap is at least $\lambda_0/2$.

For fixed $r$, Supplement~\suppsectionlink{7} replaces $b_0Z$ by $b_0\sum_{l=1}^r Z_l\chi_l(t)$, using independent signs independent of the height construction and translated smooth tapers on disjoint intervals. Only the first block carries rare cells, all on its plateau. Each baseline block has the same positive eigenvalue $\lambda_*$; the first baseline eigenfunction is constant on the plateau, so the paired contrast is again orthogonal to it. The other $r-1$ projections are common. This gives separation for $0<\delta\le\lambda_*/2$ with sufficiently small activation. At fixed cell width, a smooth compactly supported bump preserves $I_d>0$ and the contrast. Shrinking $b_1$ and, for the tapered baseline, $b_0$ accommodates any prescribed finite collection of positive derivative bounds. The resulting admissible gap can be smaller.

\noindent\textit{Six-trial illustration.}
For $d=3$, $\tau_3=2/35$. Write $D_*=2\omega(\xi+\omega)K_3\varepsilon$. Table~\ref{tab:design} compares the same alternatives under two allocations.
\begin{table}[ht]
\centering\caption{Six-trial designs for the same pair of latent laws. Response probabilities are conditional on the visit times.}\label{tab:design}
\begin{tabular}{lll}\toprule
Counts & Full response law & Covariance difference at peaks\\\midrule
$(2,2,2)$ & Equal for every time vector & $D_*$\\
$(3,2,1)$ & All-success probabilities differ near the peaks & $D_*$\\\bottomrule
\end{tabular}
\end{table}

For $(2,2,2)$ every subset total is even, so the degree argument gives equality at all times. Exact rational enumeration checks all $4^3$ peak assignments and $2^6$ response patterns for this row. For $(3,2,1)$ place the triple at peak 1 and the other visits at peak 3. The all-success difference there is $D_*$ and continuity makes it nonzero on a set of positive time volume.

\noindent\textit{Identification at any fixed budget.}
For arbitrary fixed positive counts $\mathbf m$, the off-diagonal $D_d$ and $C_d$ are identifiable if and only if there exist disjoint sets of visits $A,B$ with
\[
 \sum_{j\in A}m_j\ge d,\qquad \sum_{j\in B}m_j\ge d .
\]
The equivalence also holds for each fixed $r$ on $\G_\delta^r$ for $0<\delta\le\delta_*$. Select $d$ trials deterministically from each group and discard unused visits. Theorem~\ref{thm:id} applies to this marginal experiment. Conversely, in the construction above every surviving parameter-dependent term requires at least two distinct cells of degree at least $d$ (Supplement~\suppsectionlink{6.2}). Their visits supply the two disjoint groups. Without them the same smooth alternatives have identical observation laws and separated targets. The criterion is impossible below $2d$ and reduces to~\eqref{eq:allocation} at equality. With surplus trials, thinning gives the upper bound for the retained design; the optimal rate using all trials remains open.

\section{Minimax risks after identification}\label{sec:rates}
For the rest of the paper the per-subject budget is $2d$. A valid allocation divides the visits into two groups of trial degree $d$ each. Among all such allocations, let $w$ be the smallest possible number of visits in the smaller group,
\[
 w=\min_{A\in\mathcal A(\mathbf m)}\min\{|A|,J-|A|\}.
\]
Assume throughout that $\mathcal A(\mathbf m)\ne\varnothing$. The effective dimensions in~\eqref{eq:dimensions} are $c_0=\max(1,J/k)$ for a fixed covariance value and $c_1=\max(1,(J-1)/k)$ for a spectral projection. They determine the squared-risk exponents $\alpha_\nu=2\beta/(2\beta+c_\nu)$. The powers of $\log n$ in the attained upper bounds also depend on the multiplicity of the most costly resolutions. For the point target and, when $J>2$, for the projection, the corresponding indices are
\begin{equation}\label{eq:H}
 H_0=\begin{cases}0&k<J,\\J-1&k\ge J,\end{cases}\qquad
 H_1=\begin{cases}0&k<J-1,\\w&k=J-1,\\w-1&k>J-1.\end{cases}
\end{equation}
For $J=2$ a separate rectangular estimator attains the one-dimensional projection rate for every $k\ge1$. Projection upper bounds use fixed $r$ and a known positive lower bound on the boundary gap. The lower constructions realize gaps up to a constant $\delta_*>0$ depending on the fixed class and rank (Supplement~\suppsectionlink{7}).

\begin{theorem}[Design-dependent minimax bounds]\label{thm:rates}
Fix the class parameters in Section~\ref{sec:model}. For all sufficiently large $n$,
\begin{equation}\label{eq:main-point}
 c n^{-\alpha_0}\le\mathcal R_0(n)
 \le C n^{-\alpha_0}(\log n)^{H_0(2-\alpha_0)}.
\end{equation}
For a fixed rank $r$ and $0<\delta\le\delta_*$, when $J>2$,
\begin{equation}\label{eq:main-proj}
 c n^{-\alpha_1}\le\mathcal R_1(n)
 \le C n^{-\alpha_1}(\log n)^{H_1(2-\alpha_1)}.
\end{equation}
When $J=2$, for the same $r$ and $0<\delta\le\delta_*$ and every $k\ge1$,
\begin{equation}\label{eq:paired}
 \mathcal R_1(n)\asymp n^{-2\beta/(2\beta+1)}.
\end{equation}
The upper bounds on projections remain valid for any fixed known positive gap lower bound. The pointwise bounds also hold with $C_d$ replaced by $D_d$.
\end{theorem}

At the fixed trial budget $2d$, replacing visits by within-visit repeats can lower the effective dimension, provided the design still admits a valid allocation. Below the respective thresholds $J$ and $J-1$, each additional visit increases the effective dimension by $1/k$ as long as both designs remain in that regime. Above threshold, increasing $k$ yields no further polynomial gain. Among identifiable designs with the same $J$, the multiplicities affect $w$ and hence the attained projection logarithm. Equal polynomial exponents imply neither equal finite-sample risks nor identical optimal logarithmic factors.

The point bound is sharp for $k<J$. For projections with $J>2$ it is sharp for $k<J-1$ and also for $k>J-1$ when $w=1$. At $k=J-1$ a logarithm remains even for $w=1$. In each case with a positive logarithmic power the upper and lower bounds match only in polynomial exponent.

\subsection{Smoothing on a repeated-argument set}
To estimate $D_d(s,t)$, start with the all-success regression function
$F(\mathbf x)=\E\prod_j p(x_j)^{m_j}$. For a minimizing allocation, assign its $w$ visits to the evaluation group $A$ and the remainder to $I=A^c$ (fix ties lexicographically). Substituting $s$ for every $x_j$ in $A$ and $t$ for every $x_j$ in $I$ gives $D_d(s,t)$. The coordinates in $I$ will subsequently be integrated against a direction in $L^2[0,1]$.

First smooth in the $J$ original time coordinates. Let $Q_l$ average over the dyadic cell of width $2^{-l}$ containing its argument. The detail $\Delta_l=Q_l-Q_{l-1}$ for $l\ge1$, with $\Delta_0=Q_0$, has integral kernel $d_l(x,u)$. A vector $\ell$ of $J$ nonnegative integers selects one detail per coordinate. For this vector the increment budget is
\[
 S_k(\ell)=\max\Big\{\sum_j\theta_j\ell_j:\ 0\le\theta_j\le1,\ \sum_j\theta_j\le k\Big\}.
\]
For $k<J$ this is the sum of the largest $\lfloor k\rfloor$ levels plus the fractional part of $k$ times the next level. For $k\ge J$ it is their full sum. We select the finite set $\Lambda_\nu(T)$ of levels by combining the budget with the variance cost appropriate to evaluation ($\nu=0$) or integration against a direction ($\nu=1$):
\begin{align}
 v_0(\ell)&=|\ell|_1,\\
 v_1(\ell)&=|\ell|_1-\max_{j\in I}\ell_j,\label{eq:v1}\\
 \Lambda_\nu(T)&=\{\ell:2\beta S_k(\ell)+v_\nu(\ell)\le T\}.\label{eq:cutoff}
\end{align}
On a split of $N$ subjects the all-success indicator $Y_i^*=\prod_{j,v}Y_{ijv}$ has conditional mean $F(\mathbf T_i)$ given the times. Since the times have unit joint density, the empirical oriented kernel on a finite resolution set $\Lambda$ is
\begin{equation}\label{eq:estimator}
 \widehat D_\Lambda(s,t)=\frac1N\sum_{i=1}^NY_i^*
 \sum_{\ell\in\Lambda}\prod_{j\in A}d_{\ell_j}(s,T_{ij})
 \prod_{j\in I}d_{\ell_j}(t,T_{ij}).
\end{equation}
Average this kernel with its transpose for fixed-point estimation and for the coarse Hilbert--Schmidt pilot. For the fine estimate use $\widehat D_{\Lambda_1(T)}U$, integrating in $t$ against each pilot column. The mean uses the $w$-coordinate analogue, with the response product restricted to $A$, its own point-variance cutoff and clipping to $[0,1]$. Split sizes are fixed fractions of $n$.

\begin{lemma}[Bias and variance after restriction]\label{lem:restriction}
Let $Z^+_\Lambda$ be a single subject's oriented summand in~\eqref{eq:estimator}. With $B_\Lambda=C\sum_{\ell\notin\Lambda}2^{-\beta S_k(\ell)}$ and any independent orthonormal $r$-frame $U$,
\begin{align}
 \| (\E Z^+_\Lambda-D_d)U\|_{\HS}&\le\sqrt r B_\Lambda,\label{eq:actbias}\\
 \E[\|(Z^+_\Lambda-\E Z^+_\Lambda)U\|_{\HS}^2\mid U]
 &\le r\sum_{\ell\in\Lambda}2^{v_1(\ell)} .\label{eq:actvar}
\end{align}
The uniform bias and the pointwise or integrated variance of the symmetric kernel are bounded by $B_\Lambda$ and $\sum_{\ell\in\Lambda}2^{v_0(\ell)}$, respectively.
\end{lemma}

\noindent\textit{Restriction bias.} Write $f_j=p^{m_j}$. A block's expectation before restriction is $\E\prod_j\Delta_{\ell_j} f_j(x_j)$. Each detail is bounded by one and has $L^k$ norm at most $C2^{-\beta\ell_j}$. Allocate fractions $0\le\theta_j\le1$ of the moment budget, with $\sum\theta_j\le k$. Generalized H\"older and boundedness give a factor $2^{-\beta\sum\theta_j\ell_j}$. Maximizing the exponent gives $S_k$ (Supplement~\suppsectionlink{2}). Dyadic rectangles converge in mean at every coordinate; absolute summability then permits the substitutions $x_A=s,x_I=t$. The same absolute tail bounds a directional bias and every comparison bias from an intersection of cutoff sets.

\noindent\textit{One-sided variance.} First bound $(Y_i^*)^2$ by one inside the second moment. Distinct detail vectors are then orthogonal in the independent uniform time coordinates (Supplement~\suppsectionlink{3}). Each evaluated coordinate costs at most $2^{\ell_j}$. On the integrated side, expand the product in Haar indices and sum first over the coordinate with largest level. With all remaining basis indices fixed, Bessel's inequality for that coordinate bounds the result by the squared norm of the direction times the product of the remaining basis-square sums. Thus one factor $2^{\max_I\ell_j}$ disappears. Reversing and averaging the two orientations would retain the worse of two variance envelopes. For example, on the cone with the singleton last, the symmetric envelope assigns the same variance coefficient $J-1$ to the last two nested rays.

To see the role of orientation in the expectation, let $\mathcal T$ map the $J$-variable moment to its restriction at $(s_A,t_I)$ and let $\Delta^\ell$ denote the tensor detail. Then
\[
 \E Z^+_\Lambda=\mathcal T\sum_{\ell\in\Lambda}\Delta^\ell F,
 \qquad D_d=\mathcal T\sum_{\ell}\Delta^\ell F .
\]
Only the second identity imposes symmetry in $s,t$. Transposition may change the finite-resolution target. The difference from the desired symmetric moment is already controlled by the same omitted tail. Keep $A,I$ fixed across all levels, candidate sets and their intersections in Section~\ref{sec:adapt}. Bessel saves one coordinate, at the largest integrated level. Placing the larger group in $I$ leaves only $w$ evaluated visits, so the first integrated position in any decreasing ordering is at most $w+1$. This minimizes the largest tied face below.

\begin{lemma}[Shell multiplicity]\label{lem:shell}
On one ordered cone write $s_j=\min(j,k)$, and $b_j$ for the variance cost of its $j$th ray. Put $c=\max_j b_j/s_j$ and $r_*=\#\{j:b_j=cs_j\}$. For cost $2\beta S_k+v$, the variance sum below $T$ and the absolute bias sum above $T$ have orders
\[
 (1+T)^{r_*-1}2^{cT/(2\beta+c)},\qquad
 (1+T)^{r_*-1}2^{-\beta T/(2\beta+c)},
\]
respectively. In the union of cones only faces at the largest $c$ enter the logarithmic exponent.
\end{lemma}

\noindent\textit{Which levels matter.} On the cone $\ell_{\pi(1)}\ge\cdots\ge\ell_{\pi(J)}$, put $z_j=\ell_{\pi(j)}-\ell_{\pi(j+1)}$ with $\ell_{\pi(J+1)}=0$. Increasing $z_j$ raises the first $j$ levels together. Thus $S_k=\sum_j\min(j,k)z_j$ and $v_0=\sum_j jz_j$. For $k<J$ only the last ray maximizes $j/\min(j,k)$, whereas for $k\ge J$ all $J$ rays tie, giving $H_0$ in~\eqref{eq:H}. If $q$ is the first position occupied by a member of $I$, then $\max_I\ell_j=\sum_{j\ge q}z_j$. The coefficients of $z_j$ in $S_k$ and $v_1$ are \[s_j=\min(j,k),\qquad b_j=j-\mathbf1_{\{j\ge q\}}.\] For $J>2$, $q\le w+1\le J-1$. When $k<J-1$, the last ray alone reaches $(J-1)/k$. At equality, the first $q-1$ rays can tie with it; above equality only the initial $q-1$ rays can reach the global maximum. Ordering the $w$ evaluated visits first attains the largest face. A shell of fixed cost near $T$ has order $T^{r_*-1}$ choices among $r_*$ tied rays; the exponential slack on other rays gives summable geometric factors. Cones strictly below the global maximum are exponentially smaller (Supplement~\suppsectionlink{4}). Write $E_\nu(T)$ for the sum of squared truncation-bias and sampling-variance bounds for the moment estimator (columnwise for $\nu=1$). The shell estimates give
\begin{equation}\label{eq:tradeoff}
 E_\nu(T)\lesssim (1+T)^{2H_\nu}2^{-\alpha_\nu T}
       +N^{-1}(1+T)^{H_\nu}2^{(1-\alpha_\nu)T}.
\end{equation}
Taking $T=\lfloor\log_2N+H_\nu\log_2\log_2(N+2)\rfloor$ balances the two terms at order $N^{-\alpha_\nu}(\log N)^{H_\nu(2-\alpha_\nu)}$. Centering and conversion to a projection are handled below. These cutoffs depend on the loss; an unweighted top-$k$ truncation generally retains avoidable logarithmic factors.

For example, with $J=3$ and allocation sizes $(1,2)$, consider the ordering with the two integrated coordinates first. The symmetric variance has coefficients $(1,2,2)$, whereas the oriented variance has coefficients $(0,1,2)$. At $k=1$ the respective maximizing sets are $\{2,3\}$ and $\{3\}$. The polynomial exponent is unchanged, but the symmetric shell has an extra free integer index. In an ordering with the singleton first the oriented coefficients are $(1,1,2)$; at $k=2$ the first and last rays tie. Thus the logarithm in the critical upper bound persists even for this allocation. A face count quantifies the specific absolute-sum estimator. It cannot establish a minimax logarithmic lower bound.

\subsection{Spectral projection estimation}
Use three disjoint subject splits. The first gives a symmetric coarse moment $\widetilde D$ using $S_k(\ell)\le\lfloor\log_2 N/(2\beta+c_0)\rfloor$. Project this moment onto the symmetric Hilbert--Schmidt unit ball before centering. Since $0\le D_d(s,t)\le1$, this projection contracts the error to $D_d$. The second gives the clipped mean $\widehat\mu$. Form $\widetilde C=\widetilde D-\widehat\mu\otimes\widehat\mu$ and let $U:\mathbb R^r\to L^2[0,1]$ have orthonormal columns spanning its leading subspace. Return a predetermined rank-$r$ projection if the empirical boundary gap is smaller than $\delta/2$. Otherwise set $\Pi_\perp=\Id-UU^*$, $\widetilde A=U^*\widetilde C U$ and $\widetilde B=\Pi_\perp\widetilde C\Pi_\perp|_{U^\perp}$, where $U^\perp$ denotes the orthogonal complement of the columns. On the third split estimate $C_dU$ by $z_C=\widehat D_{\rm fine}U-(\widehat\mu\otimes\widehat\mu)U$. Conditional on $(U,\widehat\mu)$ this split is independent of both preliminary estimates. The shared mean makes $U$ and $\widehat\mu$ dependent, which is allowed. For $X:\mathbb R^r\to U^\perp$ solve
\begin{equation}\label{eq:sylvester}
 X\widetilde A-\widetilde BX=\Pi_\perp z_C,\qquad U^*X=0,
\end{equation}
and return the orthogonal projection onto the columns of $U+X$. The inverse on the Hilbert--Schmidt space has operator norm at most $2/\delta$.

On the event $e=\|\widetilde C-C_d\|_{\op}\le\eta$, for a fixed sufficiently small $\eta$, the true subspace has a graph frame $U+G$ with $U^*G=0$ and $\|G\|_{\HS}=O(e)$ (Supplement~\suppsectionlink{5}). Both $U+X$ and $U+G$ have smallest singular value at least one, so their projection distance is bounded by $\sqrt2\|X-G\|_{\HS}$. The graph equation then gives
\begin{equation}\label{eq:graph-bound}
 \norm{\widehat P-P_r}_{\HS}^2
 \le C_{r,\delta}\{e^4+\norm{z_C-C_dU}_{\HS}^2\}.
\end{equation}
The pilot fourth moment has exponent $2\alpha_0$, strictly larger than $\alpha_1$, because $c_0\le2c_1$ and $\beta>0$. This is why one correction suffices even at low regularity. It is not a claim about shrinking gaps, growing rank or repeated refinement.

There are two approximations in~\eqref{eq:graph-bound}. In the true graph coordinates the off-diagonal block is $D=\Pi_\perp C_dU=\Pi_\perp(C_d-\widetilde C)U$ because $\Pi_\perp\widetilde C U=0$. Thus $\|D\|_{\HS}\le\sqrt r\,e$. Replacing the diagonal blocks in the graph equation by their pilot versions costs $O(e\|G\|_{\HS})=O(e^2)$. Replacing the off-diagonal block costs $\|\Pi_\perp (z_C-C_dU)\|_{\HS}$, a first-order quantity. Only this block needs the fine directional bandwidth. Since the argument uses the action on $U$ alone, the asymmetric fine estimate supplies everything the correction requires. On the event $e>\eta$ use the deterministic squared-loss bound $2r$; its expectation contribution is bounded by $2r\eta^{-4}\E e^4$. Thus no fixed-threshold exponential tail is needed.

Centering could otherwise reintroduce a logarithmic loss when the polynomial exponents coincide. For every $U$ the centering error in the action is bounded by $2\|\widehat\mu-\mu_d\|_2$, using clipping. For fixed-point loss one uses the scalar mean errors at both target points. Use the $w$-visit group to estimate the mean. Its effective dimension is $\max(1,w/k)$, strictly less than $c_1$ for $J>2$ and $k<J-1$. At and above the threshold its face dimension $w-1$ is no larger than $H_1$. In particular, if $w=1$ and $k>J-1$, the directional and mean squared errors are both $O(n^{-\alpha_1})$ with no logarithm. The fourth-moment and bad-event terms are $o(n^{-\alpha_1})$, even with their pilot logarithms. For $J=2$, sum all levels in the square $0\le\ell_1,\ell_2\le L$ first, giving $Q_L\otimes Q_L$. Bessel in the entire integrated averaging space costs one unit for a normalized direction, while evaluation costs $h^{-1}$ for $h=2^{-L}$. First-moment continuity gives bias $O(h^\beta)$. Balancing $h^{2\beta}$ and $(Nh)^{-1}$ gives the upper bound in~\eqref{eq:paired} with the univariate mean and the same negligible pilot remainder. Section~4.3 obtains its lower bound from the smooth submodel. 

\subsection{Minimax lower bounds}
For projection loss, Supplement~\suppsectionlink{6} replaces the four fixed cells of Section~3 by an even number $M\asymp h^{-1}$ of cells of width $h$, with paired signs. Conditional on activation, the bounded tent perturbation has increment at most $C\min(1,|t-s|/h)$. Its unconditional $k$th increment moment is therefore at most $C\varepsilon\min(1,(|t-s|/h)^k)$. Choosing $\varepsilon=c_*h^{k\beta}$ with small $c_*>0$ keeps this below $L_k|t-s|^{k\beta}$ uniformly in $h$. Marginalizing activation gives a response-probability difference of order at most $\varepsilon$ on informative time configurations. Uniform positivity of every binary response pattern then gives a KL bound proportional to $\varepsilon^2$ times the volume of these configurations.

For the fixed point use two specified tents, peaked at $s_0,t_0$, with a common height tilted by the degree-$2d$ Legendre polynomial. Moments below degree $2d$ agree, while the covariance values differ by order $\varepsilon$. A response difference requires every visit to fall in the two-tent union, of volume $O(h^J)$ in the design space. Thus $n\,\KL\lesssim n\varepsilon^2h^J$. Taking $h\asymp n^{-1/(2k\beta+J)}$ keeps the testing information bounded and gives squared risk at least $c\varepsilon^2\asymp n^{-2k\beta/(2k\beta+J)}$.

For a projection bit flip, one group of $a$ visits must enter a changed cell and the other $J-a$ visits a common partner cell: the degree requirement is $d+d$ as in Section~3. There are $O(h^{-1})$ possible partners, so summing the finitely many valid allocations gives one-subject $\KL\lesssim\varepsilon^2h^{J-1}$. The testing bandwidth is now $h\asymp n^{-1/(2k\beta+J-1)}$.

It remains to turn the latent perturbation into separation in the target loss. Let $q_j=g_j^d$ be the powered bump in cell $j$, write $f_\theta=\sum_j \gamma_jq_j$, and let $\gamma_{2l-1}=\xi+\omega\theta_l$, $\gamma_{2l}=\xi-\omega\theta_l$. The conditional-degree calculation behind Table~\ref{tab:design} gives
\begin{equation}\label{eq:maincov}
 C_\theta=C_{\rm com}+K_d\varepsilon
 \bigg(f_\theta\otimes f_\theta-\sum_j \gamma_j^2 q_j\otimes q_j\bigg).
\end{equation}
The subtracted diagonal is forced by equality of each individual height law; dropping it would change the statistical experiment. With $M$ even cells of width $h=1/M$, use translated copies of the same unit tent. The integral of $f_\theta$ is constant in $\theta$. Since $\gamma_j^2-(\gamma'_j)^2=2\xi(\gamma_j-\gamma'_j)$, the operator difference applied to the constant baseline direction is proportional to $\varepsilon(1-2h)(f_\theta-f_{\theta'})$. This vector is orthogonal to the constant. Its squared norm has order $\varepsilon^2 h$ times the Hamming distance.

Pointwise control of the nonlinear spectral remainder at each alternative would give only $O(\varepsilon^2)$ in norm. A neighboring pair differs on a shrinking support, so this estimate would not suffice uniformly. Expanding two resolvents around the same gapped baseline and subtracting term by term bounds the difference of remainders by $C\varepsilon\|C_\theta-C_{\theta'}\|_{\HS}$. The latter operator difference is at most $C\varepsilon\|f_\theta-f_{\theta'}\|_2$. The remainder is consequently smaller by a factor of order $\varepsilon$ for every Hamming distance. The squared separation is at least $c\varepsilon^2h\,d_{\rm Ham}(\theta,\theta')$. At the testing bandwidth each bit has error probability bounded away from zero on average over the cube. Summing over $M/2$ bits gives squared projection risk at least $cMh\varepsilon^2\asymp n^{-2k\beta/(2k\beta+J-1)}$. For fixed rank greater than one, place all perturbed cells on the plateau of one baseline eigenfunction and add $r-1$ unchanged orthogonal components, keeping the cluster gap fixed.

Finally, a different submodel perturbs a smooth baseline direction by signed bumps of height $h^\beta$ with no rare activation. Even if its common random sign is disclosed for bounding information, changing one bit costs only $O(h^{2\beta+1})$ per subject. At $h\asymp n^{-1/(2\beta+1)}$, squared separation is of order $h^{2\beta}$ for a point bump and at least $ch^{2\beta+1}$ per mismatched projection bit. Summation over the bits gives the same lower rate $n^{-2\beta/(2\beta+1)}$. Taking the larger lower bound gives the maxima defining $c_0,c_1$ in~\eqref{eq:dimensions}. The fixed-point and projection lower alternatives need not be least favorable for each other's loss.

\section{Adaptation without learning a unique regularity index}\label{sec:adapt}
Condition~\eqref{eq:class} is one-sided. For example, Lyapunov's inequality gives membership at every smaller moment order with the same $\beta$ and a possibly different radius. A smaller $\beta$ also gives a valid bound. Whereas \citet{gkp2025} estimate a local exponent under a scaling law, our selected index labels a resolution set. The risk guarantee applies separately to each fixed class containing the law.

Let $t_n=\lceil\log_2 n\rceil$ and fix a known $0<\beta_{\min}\le1$. On each of $[\beta_{\min},1]$ and $[1,J]$ take the coarsest equally spaced grid containing both endpoints with mesh at most $1/t_n$ (a singleton for a degenerate interval). For each grid pair $(\beta',k')$ and integer $0\le T\le2t_n$, use~\eqref{eq:cutoff} with these parameters. The budget $S_k$ is constant in $k$ for $k\ge J$. Write $\mathcal F$ for the distinct candidate sets for a given target and $\mathcal H$ for their union as a family with all pairwise intersections. Thus $|\mathcal F|=O(t_n^3)$ and $|\mathcal H|=O(t_n^6)$. For the mean use only the $w$ coordinates in $A$. The two-visit directional family consists instead of the squares $\{0,\ldots,L\}^2$, $0\le L\le t_n$.

For a linear target $\theta$, write $Z_{i,\Lambda}$ for its single-subject summand and $\theta_\Lambda=\E Z_{i,\Lambda}$ for its finite-resolution mean. For the fine action take this expectation conditionally on the preliminary splits. The symmetric moment $D_d(s_0,t_0)$ and the two point means use absolute value; the symmetric pilot $D_d$ and the oriented action $D_dU$ use Hilbert--Schmidt norm; the mean function $\mu_d$ uses $L^2$ norm. The single-subject variance envelopes are $V(\Lambda)=\sum_{\ell\in\Lambda}2^{v_0(\ell)}$ for the pilot, scalar and mean problems (in the appropriate dimensions), and $r\sum_{\ell\in\Lambda}2^{v_1(\ell)}$ for the action. Use the same $(A,I)$ for every fine candidate and intersection. For a square of level $L$ use $V=r2^L$ after summing the rectangular kernel. Each envelope is monotone under inclusion.

Set $\zeta=n^{-4}$ and take the smallest odd $B\ge(32/9)\log(|\mathcal H|/\zeta)$. From a split of size $N\ge2B$, take $B$ disjoint blocks of $b=\lfloor N/B\rfloor$ consecutive subjects, discarding the remainder. For each $\Lambda\in\mathcal H$ select the block mean $\widehat\theta_\Lambda$ with smallest median distance to the $B$ block means, counting itself. Break ties by first index in a fixed ordering. With probability at least $1-\zeta$,
\[
 \|\widehat\theta_\Lambda-\theta_\Lambda\|\le R_\Lambda
 :=3\sqrt{8V(\Lambda)/b}\qquad(\Lambda\in\mathcal H).
\]
Independence is required across subject blocks. All sets may use the same blocks. Following the comparison principle of \citet{gl2011}, define
\begin{align}
 A_\Lambda&=\max_{\Gamma\in\mathcal F}\bigl(\norm{\widehat\theta_{\Lambda\cap\Gamma}-\widehat\theta_\Gamma}-2R_\Gamma\bigr)_+,\\
 \widehat\Lambda&\in\argmin_{\Lambda\in\mathcal F}\{A_\Lambda+2R_\Lambda\}.\label{eq:selector}
\end{align}
Let $b_\Lambda=\|\theta_\Lambda-\theta\|$ and $b_\Lambda^*=\max_{\Gamma\in\mathcal F}\|\theta_{\Lambda\cap\Gamma}-\theta_\Gamma\|$. The first is the truncation bias; the second measures the change on removing $\Gamma\setminus\Lambda$ from a comparison set. On the same event, Supplement~\suppsectionlink{8} gives
\[
 \norm{\widehat\theta_{\widehat\Lambda}-\theta}
 \le\inf_{\Lambda\in\mathcal F}\{b_\Lambda+2b_\Lambda^*+5R_\Lambda\}.
\]
Cancellation in the bias of a single candidate need not persist on an intersection. For detail cutoffs, summing the norms of all omitted terms controls both biases; for squares one uses nesting and the rectangle approximation bound. The comparator therefore includes a bias beyond the risk of an individual candidate.

\begin{theorem}[Adaptation up to logarithmic factors]\label{thm:adapt}
For each fixed class with $\beta\in[\beta_{\min},1]$, $k\ge1$ and finite unknown $L_k$, there are estimators independent of $(\beta,k,L_k)$ such that
\[
 \sup_{\G}\E|\widehat C(s_0,t_0)-C_d(s_0,t_0)|^2
 \lesssim n^{-\alpha_0}(\log n)^{\alpha_0+H_0(2-\alpha_0)}.
\]
For fixed known $r,\delta>0$ and $J>2$,
\[
 \sup_{\G_\delta^r}\E\norm{\widehat P-P_r}_{\HS}^2
 \lesssim n^{-\alpha_1}(\log n)^{\alpha_1+H_1(2-\alpha_1)}.
\]
For $J=2$, the projection bound is $(n/\log n)^{-2\beta/(2\beta+1)}$. Each assertion holds for all sufficiently large $n$, with the threshold allowed to depend on the fixed class parameters.
\end{theorem}

For a fixed class, rounding the grid parameters changes the cost of any relevant level by a bounded amount. Two true-parameter cutoffs with thresholds a constant distance apart bracket the grid cutoff (Supplement~\suppsectionlink{8.3}). This yields the bias and variance at the fixed parameter, including at critical indices. Replacing $n$ in the known-regularity bound by the block size of order $n/\log n$ adds $\alpha_\nu$ to the logarithmic exponent. In particular, $w=1$, $J>2$ and $k>J-1$ give $(n/\log n)^{-\alpha_1}$ for projections. Necessity of this additional factor remains open.

\noindent\textit{Implementation.} Split subjects in their given order into three consecutive groups with sizes differing by at most one, assigning extra subjects to earlier groups. For known regularity use the ordinary split averages and deterministic thresholds of Section~\ref{sec:rates}: the coarse $S_k$ cutoff for the pilot, the balanced point-variance cutoff for the mean and scalar moment, and the balanced directional cutoff for the action (the square specified in Section~4.2 when $J=2$). For unknown regularity replace each linear estimate by its selected medoid above. The class radius enters the proof's balancing threshold alone; all penalties use the displayed envelopes.

For a point target use split one for the scalar moment and split two for both point means. Clip each to $[0,1]$ after estimation, then subtract the product of the means. For projections use split one for the symmetric pilot, projected onto the symmetric Hilbert--Schmidt unit ball, and split two for the pointwise clipped mean. Form the centered pilot as in Section~4.2. On passing its gap check, use split three for the action on the pilot frame. Project the action onto the radius-$\sqrt r$ ball, subtract $\widehat\mu(\widehat\mu^*U)$ using the same mean, and apply~\eqref{eq:sylvester} and the graph projection. Return zero for an insufficient scalar sample, or the projection onto the first $r$ Haar functions for an insufficient projection sample or a failed gap check. An insufficient split has $N<2B$ in adaptive mode or $N=0$ in known-regularity mode.

\section{An expected-jump-activity example}\label{sec:jump}
Intermittent changes in latent composition can yield large increments on a small fraction of subjects. An interval-wise bound on the expected number of changes gives a regularity class with sharp rates for fixed-point covariance and, at the admissible fixed gaps, for rank-one projections. Let $\mathcal J(\kappa_J)$ be the class of $[0,1]$-valued c\`adl\`ag, piecewise constant paths with finitely many jumps almost surely and
\[
 \E N_p(I)\le\kappa_J |I|
\]
for every interval $I$, where $N_p$ counts jumps. This controls expected activity, not a pathwise maximum or a history-conditional intensity. Since $|p(t)-p(s)|\le\mathbf1_{\{N_p((s,t])\ge1\}}$ for $s<t$, taking expectations shows that this class is contained in $\G(1,1,\kappa_J)$. Bounded increments also give membership at $(k,1/k)$ for $k>1$; the weak-regime exponents depend on $k\beta$ and give the same bounds.

\begin{corollary}[Point and rank-one risks under expected jump control]\label{cor:jump}
For an identifiable fixed design and $\kappa_J>0$, the fixed off-diagonal covariance risk on $\mathcal J(\kappa_J)$ is of order $n^{-2/(J+2)}$. For rank one and a sufficiently small fixed positive eigengap, its spectral projection risk is of order $n^{-2/(J+1)}$.
\end{corollary}

The lower construction for projections activates $1/h$ disjoint intervals with probability $c_*h$. The expected number of endpoints is $2c_*$ for every mesh width, while its number of jumps conditional on activation increases. This feature is permitted by the stated class and is essential to the scope of the lower bound. We make no matching claim for a fixed maximum number of jumps or for arbitrary fixed rank within the pure-jump class.

For $J=2,3,4,6$, the point exponents are $1/2,2/5,1/3,1/4$, and the rank-one projection exponents are $2/3,1/2,2/5,2/7$. These exponents compare identifiable designs at the same $n$ and the same $2d$ trials per subject whenever the listed visit counts are feasible. The paired design $(d,d)$ minimizes $J$ among identifiable designs. This is an exponent comparison, not a Blackwell ordering or a finite-budget optimality theorem.

\section{Discussion}
At a fixed budget of $2d$ trials, replication within a visit gives powers of the latent probability at one time; independently timed visits give additional arguments of the joint moment. If whole visits cannot be partitioned into two groups of degree $d$, two laws can agree on every observed response pattern and differ in covariance. Increasing the number of independent subjects preserves that equality of laws. Once the partition exists, the number of distinct times determines the polynomial cost of smoothing, and the allocation can still affect its logarithmic cost.

For example, $(3,1,1,1)$ and $(2,2,1,1)$ are both identifiable at $d=3$ with $J=4$. Their smallest evaluation groups have $w=1$ and $w=2$, respectively. At $k=1$ both give the same sharp rates for each loss. At $k>3$ the first attains the known-regularity projection lower bound for the gaps in Theorem~\ref{thm:rates}; the second has the same polynomial exponent with a logarithmic gap. These bounds leave the ordering of the true risks open and give no Blackwell, cost-optimality or finite-sample comparison.

The target also determines how much temporal resolution is needed. When $J-1<k<J$, point covariance still has effective dimension $J/k>1$, while a leading projection already has dimension one in its polynomial rate. The pilot supplies the subspace on which to estimate the covariance action. Integrating the fine estimate on one side saves one evaluation in its variance; the Sylvester equation turns the resulting off-diagonal action into a correction of the pilot subspace. This permits different resolutions for locating the subspace and estimating its displacement.

For a distribution-valued process $P(t)$, consider the scalar feature
$h(P)=\int H\,dP^{\otimes d_{\rm eff}}$, with bounded $H$ and minimal representation degree $d_{\rm eff}$. This target complements transport-based FPCA of distribution-valued curves \citep{zm}. At an identifiable allocation of $2d_{\rm eff}$ conditionally independent draws, products of kernel evaluations give bounded responses. A moment bound on total variation increments gives the mixed-difference upper bounds in Supplement~\suppsectionlink{10}. For a matching lower bound one additionally needs a line $P_p=(1-p)Q_0+pQ_1$ on which $h(P_p)$ retains that degree, with a nondegenerate hard family in the prescribed ball and the required gap for projections. A binary label can generate a draw from this line by sampling from the corresponding $Q_j$. This transfers testing lower bounds from labels to draws once separation of the feature targets has been checked.

With deep within-visit sampling one can estimate the feature directly at each visit. For sparse fixed designs the disjoint-group criterion covers any budget, whereas our minimax comparisons use exactly $2d$ trials. The analysis concerns independent uniform visits, a fixed trial budget and conditionally independent binary observations; projection guarantees use fixed rank and a positive boundary gap. Independent missing visits with a fixed positive complete-record probability preserve these rates (Section~\ref{sec:model} and Supplement~\suppsectionlink{11}). The optimal logarithms in the unmatched regimes, the necessary cost of adaptation, the best use of trials beyond $2d$, and sharp whole-kernel risks remain open. The design comparisons are theoretical; their finite-sample performance has not been evaluated on empirical data.

\section*{Acknowledgments}
The author used ChatGPT and Claude to assist with mathematical derivations, proof verification, numerical computations, and manuscript preparation. The author has reviewed the results and takes full responsibility for the content of this work.

\section*{Supplementary Material}
\textit{Supplement to ``\titletext''} (\citealp{supplement}). The supplement provides the mixed-difference and exponential-sum lemmas, the estimator analysis, latent-process lower constructions, fixed-rank and adaptive arguments, the jump-class proof, the conditional transfer to distribution-valued processes (S10), and the independent-masking argument (S11). No empirical data are used in the results stated here.

%% file: proofs.tex
\noindent This supplement supplies the proofs for the \mainlink{accompanying manuscript}. All class parameters, replication counts and ranks are fixed. Statements about a projection lower bound use the construction-dependent range $0<\delta\le\delta_*$.

\section{Notation and elementary consequences}\proofanchor{1}
Let $\mathbb L=L^2[0,1]$. For $f,g\in\mathbb L$, $f\otimes g$ maps $u$ to $f\inner{g}{u}$. Adjoints are denoted by $^*$; the true graph coordinate below is denoted by $G$, not by an asterisk. All integrals without an indicated measure are Lebesgue integrals. We use $N$ for a split size and $n$ for the total number of subjects, with every split size bounded below by a fixed positive multiple of $n$.

Fix an allocation $A$ satisfying $\sum_{j\in A}m_j=d$ and orient it so $a=|A|\le b=J-a$; put $I=A^c$. For the best logarithm minimize $a$ subject to $a\le J-a$. Products at a single center use its conditionally independent trials. Conditional expectation of the product of all $2d$ responses is
\[
 F(\mathbf t)=\E\prod_{j=1}^Jp(t_j)^{m_j}.
\]
For $x,y\in[0,1]$, $|x^m-y^m|\le m|x-y|$. Lyapunov's inequality gives $\E|p(t)-p(s)|\le L_k^{1/k}|t-s|^\beta$. Thus $F$ and all lower-order moment functions have unique continuous versions. Their restrictions are determined by their almost-everywhere values. This also implies continuity of $D_d$, $\mu_d$ and $C_d$. Since $p^d$ is bounded, $C_d$ is a covariance of a $\mathbb L$-valued variable with finite second moment and hence defines a positive trace-class operator.

\section{Mixed differences and an absolutely convergent expansion}\proofanchor{2}\label{sec:mixed}
\begin{lemma}[Fractional allocation of moment regularity]\label{lem:mixed}
Let $X_j\in[0,1]$, with $\E X_j^k\le L a_j^{k\beta}$. For $0\le\vartheta_j\le1$ and $\sum_j\vartheta_j\le k$,
\[
 \E\prod_jX_j\le L^{\sum_j\vartheta_j/k}\prod_ja_j^{\beta\vartheta_j}.
\]
The factors with $\vartheta_j=0$ can be omitted from the right side.
\end{lemma}
\begin{proof}
Use generalized H\"older with exponents $k/\vartheta_j$ and an extra constant factor for the unused reciprocal exponent. A factor with zero exponent allocation is bounded by one. Because $k/\vartheta_j\ge k$ and $X_j\le1$, $\E X_j^{k/\vartheta_j}\le\E X_j^k$. Taking the appropriate powers proves the inequality. Assigning unit weights to the smallest $a_j$ and a fractional weight to the next gives the strongest bound of this form. No independence of the increments is used.
\end{proof}

Let $Q_\ell$ average over dyadic cells of length $2^{-\ell}$, using half-open cells and including 1 in the final cell. Set $\Delta_0=Q_0$ and $\Delta_\ell=Q_\ell-Q_{\ell-1}$ for $\ell\ge1$. An orthonormal basis of the range of $\Delta_\ell$ is denoted $\{\psi_{\ell v}\}_{v=1}^{N_\ell}$, with $N_0=1$ and $N_\ell=2^{\ell-1}$ for $\ell\ge1$. Its kernel is
\[
 d_\ell(x,t)=\sum_v\psi_{\ell v}(x)\psi_{\ell v}(t),\qquad
 \sum_v\psi_{\ell v}(x)^2=N_\ell.
\]
The second identity uses the stated endpoint convention.

For $f_j(t)=p(t)^{m_j}$, Jensen's inequality and the increment condition imply
\[
 \norm{\Delta_\ell f_j(x)}_{L^k(\Prb)}\le C2^{-\beta\ell},\quad
 |\Delta_\ell f_j(x)|\le1.
\]
For $\ell\ge1$ this follows by subtracting $f_j(x)$ inside each average; for $\ell=0$ use boundedness. Both averages lie in $[0,1]$, giving the displayed pointwise bound even for a signed detail. Applying Lemma~\ref{lem:mixed}, with the moment constants absorbed into $C$, gives
\begin{equation}\label{eq:block}
 \left|\E\prod_{j=1}^J\Delta_{\ell_j}f_j(x_j)\right|
 \le C2^{-\beta S_k(\ell)}.
\end{equation}
Here $S_k$ is the top-$k$ sum defined in the \mainlink{manuscript}, with $S_k=|\ell|_1$ when $k\ge J$.

Since $S_k(\ell)\ge\max_j\ell_j$ and at most $(b+1)^J$ vectors have maximum at most level $b$, the sum of the bounds in~\eqref{eq:block} is finite. Moreover, $Q_Lf_j(x_j)\to f_j(x_j)$ in $L^k(\Prb)$ for every $x_j$. Boundedness and a telescoping product show convergence of the corresponding product expectations. Expanding the finite products and then using absolute convergence gives
\begin{equation}\label{eq:expansion}
 F(\mathbf x)=\sum_{\ell\in\N^J}
    \E\prod_j\Delta_{\ell_j}f_j(x_j).
\end{equation}
The convergence is uniform, and substitution of repeated arguments is legitimate. For any finite set $\Lambda$, the omitted blocks and any subset of them have absolute sum bounded by
\begin{equation}\label{eq:bias}
 B_\Lambda=C\sum_{\ell\notin\Lambda}2^{-\beta S_k(\ell)}.
\end{equation}
There is no use of orthogonality after restriction in this bias argument.

\section{Variance before and after a directional action}\proofanchor{3}\label{sec:variance}
Let $Z_{i,\Lambda}(s,t)$ be the symmetrized summand in the manuscript estimator. Its expectation is the average of the oriented finite restriction from~\eqref{eq:expansion} and its transpose. Each has the same uniform bound on the omitted tail. The all-success response satisfies $(Y_i^*)^2\le1$. Consequently, its second moment is bounded by the integral over independent uniform times of the square of the unweighted kernel sum. Different level vectors are orthogonal as functions of these time variables, even after evaluating several arguments at the same $s$ or $t$. Thus
\begin{equation}\label{eq:variance0}
 \E|Z_{i,\Lambda}(s,t)-\E Z_{i,\Lambda}(s,t)|^2
 \le V_0(\Lambda):=\sum_{\ell\in\Lambda}2^{|\ell|_1}.
\end{equation}
The same bound holds for the Hilbert--Schmidt second moment, after integration in $(s,t)$. Symmetrization uses the convexity of the square and does not require the two groups to have equal sizes.

For the fine estimate let $Z^+_{i,\Lambda}$ denote the unsymmetrized summand with $I$ integrated. Its expectation is the oriented restriction of the same expansion, with absolute omitted tail bounded by~\eqref{eq:bias}. For a unit vector $u\in\mathbb L$, choose $j_*$ with maximal $\ell_j$ among the coordinates in $A^c$. For each fixed choice of the remaining basis indices, Bessel's inequality in coordinate $j_*$ gives
\begin{align}
 &\sum_{(v_j:j\notin A)}\left|\int u(t)\prod_{j\notin A}\psi_{\ell_jv_j}(t)\,dt\right|^2\\
 &\quad\le\int u(t)^2\prod_{j\notin A,\ j\ne j_*}
     \sum_{v_j}\psi_{\ell_jv_j}(t)^2\,dt
 =\prod_{j\notin A,\ j\ne j_*}N_{\ell_j}.\label{eq:bessel}
\end{align}
The evaluation on the other side contributes $\prod_{j\in A}N_{\ell_j}$. Integrating over $s$ leaves this constant unchanged. Orthogonality in the observed time coordinates continues to hold after integration against $u$. Keep this single orientation for every level and every candidate, including intersections. Therefore, for orthonormal columns $U=(u_1,\ldots,u_r)$,
\begin{equation}\label{eq:variance1}
 \E\norm{(Z^+_{i,\Lambda}-\E Z^+_{i,\Lambda})U}_{\HS}^2
 \le V_1(\Lambda):=r\sum_{\ell\in\Lambda}2^{v_1(\ell)}.
\end{equation}
The same calculation is valid conditionally on a random $U$ independent of this subject. Only $L^2$ normalization is required. In particular, clipping eigenfunctions or assuming their uniform boundedness is unnecessary.

The bias in the directional norm is at most $\sqrt r B_\Lambda$ because the kernel has uniform bias at most $B_\Lambda$. This crude but valid bound is sufficient. A sharper directional bias cannot be inferred by retaining tensor orthogonality on the repeated-argument set.

\section{Exponential sums on ordered cones}\proofanchor{4}\label{sec:cones}
\begin{lemma}[Weighted cone sums]\label{lem:cone}
Fix $s_j>0$, $b_j\ge0$, $1\le j\le p_*$, and $\beta>0$. Let $c=\max_jb_j/s_j>0$, let $r_*$ be the number of maximizers, and set $H=r_*-1$. For $z\in\N^{p_*}$, put $S=s\cdot z$, $v=b\cdot z$ and $\mathfrak c=2\beta S+v$. Uniformly for $T\ge1$,
\begin{align}
 \sum_{\mathfrak c\le T}2^v&\asymp(1+T)^H2^{cT/(2\beta+c)},\label{eq:cone-var}\\
 \sum_{\mathfrak c>T}2^{-\beta S}&\asymp(1+T)^H2^{-\beta T/(2\beta+c)}.\label{eq:cone-bias}
\end{align}
The constants depend on the displayed fixed coefficients, not on $T$.
\end{lemma}
\begin{proof}
Write $\mathfrak c_j=2\beta s_j+b_j$, $\eta=c/(2\beta+c)$ and $\eta_b=\beta/(2\beta+c)$. Then
\[
 d_j=\eta \mathfrak c_j-b_j\ge0,\qquad \sigma_j=\beta s_j-\eta_b \mathfrak c_j\ge0,
\]
with equality in both cases exactly on the maximizing set $\mathcal M$. Fix a shell width $W>2\max_j \mathfrak c_j$. For the $r_*$ maximizing coordinates, the number of lattice points in a shell $[t,t+W]$ is $O((1+t)^{r_*-1})$: fix all but one of them, leaving a bounded number of choices for the last. A matching lower bound for sufficiently large $t$ is obtained by letting the first $r_*-1$ coordinates range independently up to a small fixed multiple of $t$ and selecting the last to make the sum lie in the shell. This also covers real coefficients; the rounding error is less than $\max_j \mathfrak c_j<W$.

For the first sum, fix the nonmaximizing vector $z_{\mathcal M^c}$ and write its total cost $u_0=\sum_{\mathcal M^c}\mathfrak c_jz_j$. On the maximizing coordinates, $v=\eta \mathfrak c$ and the sum of $2^{\eta \mathfrak c}$ up to $T-u_0$ is bounded by $C(1+T)^H2^{\eta(T-u_0)}$. Multiplication by the other coordinates gives an extra factor $\prod_{\mathcal M^c}2^{-d_jz_j}$. Summing their geometric series proves the upper bound in~\eqref{eq:cone-var}. Setting them to zero and counting a fixed-width shell immediately below $T$ proves the lower bound.

For the tail, on all coordinates $2^{-\beta S}=2^{-\eta_b \mathfrak c}\prod_{\mathcal M^c}2^{-\sigma_jz_j}$. If $u_0\le T$, the maximizing-coordinate tail is at most $C(1+T)^H2^{-\eta_b(T-u_0)}$; if $u_0>T$, the whole maximizing-coordinate sum is bounded, and $2^{-\eta_b u_0}\le2^{-\eta_b T}$. Summing the geometric factors gives the upper bound. For the lower bound set $z_{\mathcal M^c}=0$ and use the shell immediately above $T$. Small $T$ is absorbed into constants. This proves both claims.
\end{proof}

For an ordered cone $\ell_{\pi(1)}\ge\cdots\ge\ell_{\pi(J)}\ge0$, write $z_j=\ell_{\pi(j)}-\ell_{\pi(j+1)}$, with $\ell_{\pi(J+1)}=0$. Then
\[
 S_k(\ell)=\sum_{j=1}^J\min(k,j)z_j.
\]
For pointwise and Hilbert--Schmidt variance, $b_j=j$. If $k<J$, the unique maximizing ray is $j=J$, giving $c_0=J/k$ and $H_0=0$. If $k\ge J$, all rays maximize, giving $c_0=1$ and $H_0=J-1$.

Let $q$ be the position of the first integrated coordinate. In the gap variables $\max_{I}\ell_j=\sum_{j\ge q}z_j$, so
\begin{equation}\label{eq:ray}
 s_j=\min(k,j),\qquad b_j=j-\mathbf1_{j\ge q},\qquad 1\le q\le a+1.
\end{equation}
For $J>2$, $a\le\lfloor J/2\rfloor$ implies $q\le J-1$. For $j<q$ the ratios $b_j/s_j$ are at most $\max(1,a/k)$; for $q\le j<J$ they are either $(j-1)/j<1$ or $(j-1)/k<(J-1)/k$. Thus if $k<J-1$ all these ratios are strictly below $(J-1)/k$ and only $J$ attains it. If $k=J-1$, the ratios reaching one are precisely those for $j<q$ and $j=J$. If $k>J-1$, only $j<q$ reach one: the cone with $q=1$ has a strictly smaller maximum. Each global maximum has been attained since we may put all $a$ evaluated centers first. Shell multiplicity minus one, maximized only over cones reaching the global exponent, is therefore $0,a,a-1$ in the three regimes. In cones with strictly smaller exponent, exponential slack absorbs their polynomial shell counts in each bound. Boundary overcounting is bounded by $J!$. This proves the assertions for every allocation, including a tie in group sizes. For $J=2$ we use the rectangle below.

For a fixed $k$ the geometric factors are finite. For example, the nonmaximizing contributions contain
\[
 \prod_{j:d_j>0}(1-2^{-d_j})^{-1},\qquad
 \prod_{j:\sigma_j>0}(1-2^{-\sigma_j})^{-1}.
\]
These factors can diverge near a critical $k$. Thus no fixed-parameter equivalence is asserted uniformly along $k=k_n$ approaching a boundary. Finite sums remain valid there.

Combining Lemma~\ref{lem:cone} with Sections~\ref{sec:mixed}--\ref{sec:variance}, the sum of squared truncation bias and variance bounds for the moment estimate on $\Lambda_\nu(T)$ is bounded by
\[
 C\{(1+T)^{2H_\nu}2^{-\alpha_\nu T}
       +N^{-1}(1+T)^{H_\nu}2^{(1-\alpha_\nu)T}\}.
\]
Balance the two terms by taking $2^T\asymp N(\log N)^{H_\nu}$. This yields $N^{-\alpha_\nu}(\log N)^{H_\nu(2-\alpha_\nu)}$.

\section{Centering and the pilot correction}\proofanchor{5}\label{sec:pilot}
\subsection{Mean estimation}\proofanchor{5.1}
A valid group of $a$ centers has total trial degree $d$. Its response product is an unbiased observation of $\prod_{j\in A}p(T_j)^{m_j}$. The preceding arguments in $a$ dimensions give a scalar or $L^2$ mean estimate with exponent based on $c_\mu=\max(1,a/k)$. Clipping to $[0,1]$ cannot increase either loss. For $\widehat\mu,\mu\in[0,1]$,
\begin{equation}\label{eq:centering}
 \norm{\widehat\mu\otimes\widehat\mu-\mu\otimes\mu}_{\HS}
 \le2\norm{\widehat\mu-\mu}_2.
\end{equation}
At fixed points the analogous bound is the sum of the two scalar errors. An $L^2$ guarantee alone is not used for point evaluation.

For the chosen group $a\le J/2$, $c_\mu=\max(1,a/k)$. When $J>2$ and $k<J-1$ this is strictly below $c_1$, so every mean logarithm is absorbed. When $k\ge J-1$, its face dimension is $a-1$, at most the directional $H_1$. For $J=2$ the mean is univariate. For the point risk, either $c_\mu<c_0$ or $k\ge J$ and $a-1\le J-1$. These comparisons apply also with effective sample size $n/\log n$. Centering therefore preserves the improved strong-regime rate, including $a=1$.

\subsection{Fourth moment and fixed-threshold pilot failure}\proofanchor{5.2}
One may use the simpler set $\{S_k(\ell)\le K\}$ for a known-regularity pilot, where $K=\lfloor\log_2 N/(2\beta+c_0)\rfloor$. Polynomial counting gives bias at most $C(K+1)^{J-1}2^{-\beta K}$, second moment at most $V=C(K+1)^J2^{c_0K}$, and a deterministic bound $B_K=C(K+1)^J2^{c_0K}$ on each kernel's Hilbert--Schmidt norm. The latter follows from $|d_\ell|\le2^\ell$ and summation over level vectors.

For independent centered Hilbert-space variables $Z_i$ with second moment at most $V$ and norm at most $B_K$, expansion of the fourth power of the norm of their sum gives
\begin{equation}\label{eq:fourth}
 \E\norm{N^{-1}\sum_iZ_i}^4\le C\{V^2/N^2+B_K^2V/N^3\}.
\end{equation}
Indeed terms with an index appearing once vanish by conditioning; the remaining terms have either two pairs of indices or all four indices equal. Cauchy--Schwarz bounds a paired term by $V^2$ and a coincident term by $B_K^2V$. With the chosen $K$, $B_K^2/(NV)\to0$ up to fixed logarithms, since the chosen envelopes satisfy $B_K,V\asymp (K+1)^J2^{c_0 K}$, giving fourth moment $N^{-2\alpha_0}\operatorname{polylog}(N)$. For the mean split, use the same fourth-moment calculation in $w$ dimensions with its own cutoff. At the point-variance cutoff in the manuscript, $v_0\le c_\mu S_k$ implies $v_0\le c_\mu T/(2\beta+c_\mu)$ on the set. Its second-moment and uniform summand envelopes are thus $N^{1-\alpha_\mu}\operatorname{polylog}N$, where $\alpha_\mu=2\beta/(2\beta+c_\mu)\ge\alpha_0$. Its bias is $N^{-\alpha_\mu/2}\operatorname{polylog}N$ by the cone tail. Adding the deterministic approximation bias before pointwise clipping, which contracts the $L^2$ error, gives for the ordinary mean estimator
\[
 \E\|\widehat\mu-\mu_d\|_2^4\lesssim N^{-2\alpha_\mu}\operatorname{polylog}(N).
\]
Project the symmetric pilot average onto the symmetric Hilbert--Schmidt unit ball. It contains $D_d$, so projection preserves the bound toward $D_d$ after the pilot bias is included. By~\eqref{eq:centering} and $(x+y)^4\le8(x^4+y^4)$,
\[
 \E e^4\le 8\E\|\widetilde D-D_d\|_{\HS}^4+128\E\|\widehat\mu-\mu_d\|_2^4 .
\]
Here $e=\|\widetilde C-C_d\|_{\op}$. Section~S8.4 treats the selected medoid separately.

Fix the threshold $\eta>0$ of the graph lemma below. Markov gives
\begin{equation}\label{eq:bad}
 2r\Prb(e>\eta)\le 2r\eta^{-4}\E e^4
 = O(n^{-2\alpha_0}\operatorname{polylog}n)=o(n^{-\alpha_1}).
\end{equation}
Here $2\alpha_0>\alpha_1$ follows from $c_0\le2c_1$ and $\beta>0$. The factor $2r$ bounds squared loss for any returned rank-$r$ projection, including a fallback.

\subsection{Deterministic graph lemma}\proofanchor{5.3}
\begin{lemma}[One correction of a spectral subspace]\label{lem:graph}
Let $C$ be positive compact with $\lambda_r(C)-\lambda_{r+1}(C)\ge\delta$. Let $\widetilde C$ be self-adjoint compact and $e=\norm{\widetilde C-C}_{\op}$. Let $U$ span its top $r$ eigenspace. There is $\eta=\eta(r,\delta,\norm C)>0$ such that if $e\le\eta$, the empirical gap exceeds $\delta/2$, the true top subspace is a graph $\operatorname{range}(U+G)$ with $U^*G=0$ and $\norm G_{\HS}\le C_{r,\delta}e$, and the estimator defined by the Sylvester equation satisfies
\[
 \norm{\widehat P-P_r}_{\HS}^2
 \le C_{r,\delta}\{e^4+\norm{z_C-CU}_{\HS}^2\}.
\]
\end{lemma}
\begin{proof}
Weyl's bound gives the empirical gap at least $\delta-2e$. To obtain the graph, let $V$ be an orthonormal basis of the true subspace. The off-diagonal part of its eigen-equation relative to $U$ is a Sylvester equation whose spectral intervals are separated by at least $\delta-e$. Its inverse, represented by an exponentially convergent integral after a scalar shift, bounds $\norm{(\Id-UU^*)V}_{\HS}\le\sqrt r e/(\delta-e)$. For small $e$, $U^*V$ is invertible. With $\Pi_\perp=\Id-UU^*$ put $G=\Pi_\perp V(U^*V)^{-1}$; the principal-angle bound gives $\norm G_{\HS}\le C_{r,\delta}e$.

Write $A_C=U^*CU$, $B_C=\Pi_\perp C\Pi_\perp |_{U^\perp}$ and $D=\Pi_\perp CU$. Invariance of the true subspace gives the graph equation
\begin{equation}\label{eq:riccati}
 D+B_CG=GA_C+GD^*G.
\end{equation}
The right side uses only an estimate of $CU$; no self-adjoint fine operator enters the argument. Since $\Pi_\perp \widetilde C U=0$, $D=\Pi_\perp(C-\widetilde C)U$ and $\norm D_{\HS}\le\sqrt r e$. The two diagonal blocks of $C-\widetilde C$ have operator norm at most $e$. Substitution of~\eqref{eq:riccati} into $G\widetilde A-\widetilde BG$ shows that its difference from $D$ has Hilbert--Schmidt norm $O(e^2)$ (the quadratic graph term is $O(e^3)$).

The inverse of $X\mapsto X\widetilde A-\widetilde BX$ is
\[
 Y\longmapsto\int_0^\infty e^{t\widetilde B}Y e^{-t\widetilde A}\,dt,
\]
with norm at most $2/\delta$; shifting both diagonal blocks by the same scalar makes the integrability immediate. Subtracting the equation for $X$ yields
\[
 \norm{X-G}_{\HS}\le C_{r,\delta}\{e^2+\norm{z_C-CU}_{\HS}\}.
\]
Finally, for $W_X=U+X$ and $W_G=U+G$, both smallest singular values are at least one because $U^*X=U^*G=0$. The distance from an orthonormal basis of one column space to the other is bounded by $\norm{W_X-W_G}_{\HS}$, using its orthonormalization and the fact that the inverse square root of its Gram matrix has norm at most one. Applying this in both directions bounds projection distance by $\sqrt2\norm{X-G}_{\HS}$. This remains valid for large $X$. Squaring proves the assertion.
\end{proof}

Condition on $(U,\widehat\mu)$, which is independent of the fine split: the same clipped mean may center the pilot and fine action because \eqref{eq:centering} gives the deterministic bound $\|(\widehat\mu\otimes\widehat\mu-\mu_d\otimes\mu_d)U\|_{\HS}\le2\|\widehat\mu-\mu_d\|_2$ for every orthonormal frame $U$. Apply~\eqref{eq:variance1} conditionally. On bad events, two rank-$r$ projections have squared Hilbert--Schmidt distance at most $2r$. The known-regularity pilot just described has negligible contribution, since
\[
 2\alpha_0-\alpha_1>0\quad\Longleftrightarrow\quad
 2\beta+2c_1-c_0>0,
\]
and $c_0\le2c_1$. This establishes the projection upper bound for every $\beta>0$.

\subsection{The two-center exception}\proofanchor{5.4}
For $J=2$, use the single rectangular projection $Q_L\otimes Q_L$ with cell width $h=2^{-L}$. The first-moment continuity of $p^d$ gives uniform bias $Ch^\beta$. Apply Bessel to the entire averaging space on the integrated side, before expanding its levels. Since its squared basis sum is $h^{-1}$, the directional second moment is at most $rh^{-1}$. Thus the fine risk is $C(h^{2\beta}+1/(Nh))$, minimized at $h\asymp N^{-1/(2\beta+1)}$. The mean is univariate. The coarse pilot and Lemma~\ref{lem:graph} finish the proof without a logarithm. Summing bounds separately over rectangular detail blocks would lose this conclusion.

\section{Latent-process constructions and exact observation matching}\proofanchor{6}\label{sec:lower}
\subsection{Legendre heights}\proofanchor{6.1}
Let $\nu_0$ be uniform on $[-1,1]$ and let $L_d$ be the Legendre polynomial normalized by $L_d(1)=1$. Its elementary orthogonality and leading coefficient give
\[
 |L_d(w)|\le1,\quad \int w^jL_d(w)\,d\nu_0(w)=0\ (j<d),\quad
 \tau_d:=\int w^dL_d(w)\,d\nu_0(w)>0.
\]
Choose $\xi>\omega>0$ and $\rho>0$ with $\rho(\xi+\omega)<1$. For an even $M\ge4$ and $\theta\in\{-1,1\}^{M/2}$ set
\[
 \gamma_{2l-1}=\xi+\omega\theta_l,\qquad \gamma_{2l}=\xi-\omega\theta_l.
\]
Given a Rademacher variable $V$, let the $W_j$ be conditionally independent with density $1+\rho \gamma_j V L_d(w)$ relative to $\nu_0$. These are positive probability densities. Every single $W_j$ has marginal $\nu_0$, and conditional moments below degree $d$ are independent of $\gamma_j,V$. At degree $d$ the conditional moment is $\int w^d\,d\nu_0+\rho \gamma_jV\tau_d$.

Take independent $Z\in\{-1,1\}$ and $R\sim\operatorname{Bernoulli}(\varepsilon)$. Let $h=1/M$, $g_j(t)=\phi((t-(j-1)h)/h)$, where $\phi(x)=(1-|2x-1|)_+$ on $[0,1]$, extended by zero. Put
\begin{equation}\label{eq:rare}
 p_\theta(t)=a_0+b_0Z+b_1R\sum_{j=1}^MW_jg_j(t),
\end{equation}
with $a_0=1/2$ and positive $b_0,b_1$ small enough that the range is contained in $[\eta_0,1-\eta_0]$ for a fixed $\eta_0>0$. Supports are disjoint. Since the tents vanish at their boundaries, the sum has increment at most $C\min(1,|t-s|/h)$. With $\varepsilon=c_*h^{k\beta}$,
\begin{equation}\label{eq:rare-regularity}
 \E|p_\theta(t)-p_\theta(s)|^k
 \le C b_1^kc_*h^{k\beta}\min(1,(|t-s|/h)^k)
 \le C b_1^kc_*|t-s|^{k\beta}.
\end{equation}
The last inequality uses $\beta\le1$. Select $c_*$ small enough to enter the specified fixed ball, uniformly in $h,\theta$.

\subsection{Full binary response probabilities}\proofanchor{6.2}
Index the $2d$ individual response factors by $v$, and let $c(v)$ indicate their center. Given times, the probability of response vector $y$ is
\[
 q_\theta(y\mid\mathbf T)=\E\prod_{v=1}^{2d}
 \{(1-y_v)+(2y_v-1)p_\theta(T_{c(v)})\}.
\]
Expand this polynomial in the heights $W_j$. A term depending on $\theta$ must have nonzero conditional Legendre contributions from at least two distinct cells: a single $V$ term disappears on averaging, and a single-cell marginal is unchanged. Each such contribution requires degree at least $d$. As the total degree is at most $2d$, exactly two distinct cells, each of degree $d$, are necessary. In particular, all lower-total-degree terms agree, regardless of the common baseline $a_0+b_0Z$.

If the factors fall into cells $j\ne l$ with degree $d+d$, the exact difference is
\begin{equation}\label{eq:response-diff}
 q_\theta-q_{\theta'}=\varepsilon b_1^{2d}\rho^2\tau_d^2
 (\gamma_j\gamma_l-\gamma'_j\gamma'_l)
 \prod_{v=1}^{2d}g_{\mathrm{cell}(T_{c(v)})}(T_{c(v)})
 \prod_{v=1}^{2d}(2y_v-1).
\end{equation}
All other differences are zero. Each repeated measurement contributes its own bump factor: a center of multiplicity $m_j$ contributes the $m_j$th power. Every $q_\theta$ is at least $\eta_0^{2d}$. Therefore the elementary finite-alphabet inequality
\[
 \KL(q_\theta,q_{\theta'})\le\sum_y(q_\theta(y)-q_{\theta'}(y))^2/q_{\theta'}(y)
\]
bounds KL by a constant times the squared response difference, integrated over the observed times. The latent $R$ is integrated out, not disclosed; its square $\varepsilon^2$ is crucial.

\noindent\textit{Arbitrary fixed replication counts.}
Let $M_0=\sum_jm_j$ and use all $M_0$ factors in the labeled probability above. For every integer $a\ge0$, put $\tau_{d,a}=\int w^aL_d(w)\,d\nu_0(w)$. Conditional on $V$,
\[
 \E(W_c^a\mid V)=u_a+\rho\gamma_c V\tau_{d,a},\qquad
 \tau_{d,a}=0\quad(a<d).
\]
Fix the times, the baseline variables and the activation. In a height monomial with cell degrees $a_c$, conditional independence gives a product of these affine moments. On expanding and averaging over $V$, a nonconstant coefficient in the $\gamma_c$ requires slopes from a positive even number of distinct cells. Each such cell has $a_c\ge d$. Let $J_c$ consist of the visits whose time lies in cell $c$, assigning boundary points by a fixed convention (the bumps vanish there). Then $a_c\le\sum_{j\in J_c}m_j$, even when some factors contribute only their constant term. Distinct cells give disjoint visit sets. Any two of the contributing cells therefore witness the required capacity inequalities; terms with four or more slopes obey the same implication. Without such sets all labeled probabilities agree, including failures, at every time vector. Integrating over the common design yields identical observation laws.

Conversely, marginalizing to $d$ predetermined trials from each of two disjoint feasible groups gives an identifying $2d$-trial design by S1 and S6.4. At $M_0=2d$ the groups exhaust all trials and have equal totals; at $M_0<2d$ no witness exists. In the nonidentification pair the entire one-time law is common because each height is marginally uniform and independent of the baseline and activation. The covariance identity and resolvent separation in S6.3 depend only on the process law. The smooth replacement in S6.4 and the fixed-rank embedding in S7 therefore retain their separation on the construction-dependent positive gap range. For the embedding one conditions on all baseline signs in the preceding expansion; trials outside the perturbed plateau cannot increase a rare cell's degree. These arguments do not extend the KL volume calculation for the minimax bounds to surplus trials.

\subsection{Covariance identity and separation of spectral projections}\proofanchor{6.3}\label{sec:resolvent}
Set $q_j=g_j^d$, $f_\theta=\sum_j\gamma_jq_j$, $I_d=\int_0^1\phi^d=1/(d+1)$ and $I_{2d}=1/(2d+1)$. The mean of $p^d$ is independent of $\theta$. On different cells, the only parameter-dependent product is the degree-$d$ term in each height. Within one cell the marginal is unchanged. Indeed, on cell $j$ write $x=a_0+b_0Z$. Conditional on $R=1,Z,V$,
\[
 \E[(x+b_1g_jW_j)^d\mid Z,V,R=1]
 =m_j^0(x,t)+\rho \gamma_j V b_1^d\tau_d g_j(t)^d ,
\]
where $m_j^0$ integrates against the unperturbed uniform law. For distinct cells multiply these conditional means, then average: the two linear terms vanish and the product of shifts is $K_d \gamma_j \gamma_l q_j(s)q_l(t)$ since $\E V^2=1$. Activation contributes $\varepsilon$ only once. The marginal at a single cell is uniform after integrating $V$, so within-cell products and the centering term are common. Summing over $j\ne l$ gives
\begin{equation}\label{eq:cov-identity}
 C_\theta=C_{\mathrm{common}}+K_d\varepsilon
 \left(f_\theta\otimes f_\theta-\sum_j\gamma_j^2q_j\otimes q_j\right),
 \qquad K_d=\rho^2b_1^{2d}\tau_d^2>0.
\end{equation}
The common part differs in operator norm by $O(\varepsilon)$ from $C_0=\lambda_0\ind\otimes\ind$, where $\lambda_0=\Var((a_0+b_0Z)^d)>0$. This follows by coupling the activation law with $R=0$: bounded kernels differ by $O(\varepsilon)$ uniformly. Positivity follows from realization as a covariance and is not required of the isolated parenthesis.

For every pair $\theta,\theta'$, put $\Delta f=f_\theta-f_{\theta'}$. The paired coefficients give
\begin{align}
 \int\Delta f&=0,\qquad \int f_\theta=\xi I_d,\\
 (C_\theta-C_{\theta'})\ind&=K_d\varepsilon \xi I_d(1-2h)\Delta f,\label{eq:action}\\
 \norm{\Delta f}_2^2&=8\omega^2hI_{2d}\,d_{\rm Ham}(\theta,\theta'),\label{eq:hamming}
\end{align}
where $d_{\rm Ham}$ is Hamming distance. To verify~\eqref{eq:action}, use $\gamma_j^2-(\gamma'_j)^2=2\xi(\gamma_j-\gamma'_j)$ and $\int q_j=hI_d$. Also
\begin{equation}\label{eq:cov-difference}
 \norm{C_\theta-C_{\theta'}}_{\HS}\le C\varepsilon\norm{\Delta f}_2.
\end{equation}
For the rank-one products this follows by adding and subtracting $f_{\theta'}\otimes f_\theta$ and using uniform boundedness of $\norm f_\theta$. For the diagonal sum, the functions $q_j\otimes q_j$ are orthogonal and its squared norm is at most $C h\norm{\Delta f}_2^2$.

Here is the required remainder estimate. On the circle $\Gamma=\{z:|z-\lambda_0|=\lambda_0/2\}$, expand $(z-C_0-A)^{-1}$ in a Neumann series for $\norm A_{\op}$ sufficiently small. Contour integration gives
\[
 P(A)=P_0+\lambda_0^{-1}(P_0A P_0^\perp+P_0^\perp A P_0)+\mathcal E(A),
\]
where $P_0=\ind\otimes\ind$ and $P_0^\perp=\Id-P_0$. For two perturbations $A,B$, a term of degree $l\ge2$ in the difference of the series is a sum of $l$ products, each containing one factor $A-B$. Bound that factor in Hilbert--Schmidt norm and the remaining factors in operator norm. The resolvents on $\Gamma$ have norm at most $2/\lambda_0$. The convergent geometric derivative series yields
\begin{equation}\label{eq:remainder}
 \norm{\mathcal E(A)-\mathcal E(B)}_{\HS}
 \le C_{\lambda_0}\max(\norm A_{\op},\norm B_{\op})\norm{A-B}_{\HS}.
\end{equation}
This is a difference bound, not merely an absolute $O(\varepsilon^2)$ remainder.

By~\eqref{eq:action}, the linear term for $A=C_\theta-C_0$, $B=C_{\theta'}-C_0$ has norm at least $c\varepsilon\norm{\Delta f}$ when $M\ge4$. Equations~\eqref{eq:cov-difference}--\eqref{eq:remainder} bound its remainder by $C\varepsilon^2\norm{\Delta f}$. For small fixed $\varepsilon$ this is absorbed, uniformly over every pair of sign vectors. Hence
\begin{equation}\label{eq:projection-separation}
 \norm{P_\theta-P_{\theta'}}_{\HS}^2
 \ge c\varepsilon^2hd_{\rm Ham}(\theta,\theta').
\end{equation}
Weyl's inequality gives a gap at least $\lambda_0/2$ for sufficiently small activation. This proves actual target separation for the law-equality construction.

\subsection{Identification and smooth nonidentification}\proofanchor{6.4}
If a valid allocation exists, the continuous all-success probability restricts to $D_d(s,t)$, and a group product identifies $\mu_d$. Thus $C_d$ and its gapped projection are identified. For diagonal identification, take any $d$ individual trials and send their center times to $t$ to recover $\mu_d(t)$; send all centers to $t$ for $\E p(t)^{2d}$. Subtract the square of the mean.

If no allocation exists, keep $M\ge4$ fixed in the construction. Choose cell locations so that the required off-diagonal pair lies in two cells whose coefficient product changes; other cells preserve the paired parameterization. A fixed positive activation and sufficiently small amplitudes give different off-diagonal covariances and gapped projections but identical observation laws. The standard two-point inequality then bounds a uniform risk below by a positive constant independent of $n$.

For smooth paths, replace the tent by
\[
 \phi(x)=\exp\{4-1/[x(1-x)]\}\ind\{0<x<1\}.
\]
This bump is $C^\infty$, has height one, and all derivatives vanish at its support endpoints. Keep cell widths fixed. Any prescribed finite collection of smoothness bounds is met by shrinking $b_1$ (and, for the fixed-rank embedding, $b_0$). The integrals $I_d,I_{2d}$ remain strictly positive, so the exact law equality and separation arguments remain valid. This does not extend to analytic functions or arbitrary bounds on all derivatives simultaneously.

\subsection{KL volume for identifiable partial replication}\proofanchor{6.5}
For a one-bit change, only two cell coefficients change. In~\eqref{eq:response-diff}, a nonzero difference requires one changed cell and a second cell, with degree $d$ in each. Fix a valid allocation with $a$ centers in the first group and $b$ in the second. The changed cell has time volume $O(h^a)$, while the second group's centers must all lie in one of $M$ cells, of total volume $O(Mh^b)=O(h^{b-1})$. Add the reversed allocations and the finitely many valid subsets. Since the replication vector is fixed,
\begin{equation}\label{eq:KL-projection}
 \KL(\mathbb P_\theta,\mathbb P_{\theta'})\le C\varepsilon^2h^{J-1}
 \quad\text{when }d_{\rm Ham}(\theta,\theta')=1.
\end{equation}
No sample of latent heights or activation variables has been revealed in this bound.

Choose an even $M$ so that $h\asymp n^{-1/(2k\beta+J-1)}$ and $\varepsilon=c_*h^{k\beta}$. Shrinking the fixed $c_*$ makes neighboring $n$-subject KL at most a small constant. To spell out Assouad's reduction, map any projection estimate to its nearest member of the finite family. The triangle inequality makes its original squared loss at least one quarter of the distance between that member and the true member. Equation~\eqref{eq:projection-separation} lower bounds this by a constant times $\varepsilon^2h$ times the number of wrongly decoded bits. Under the uniform distribution on sign vectors, each bit error is bounded below by $(1-\mathrm{TV})/2$, and Pinsker's inequality bounds neighboring total variation by the square root of half the $n$-subject KL. There are $M/2$ bits, so the risk is at least $cM\varepsilon^2h=c\varepsilon^2$. This proves the rare-part exponent $2k\beta/(2k\beta+J-1)$.

\subsection{Fixed off-diagonal point lower bound}\proofanchor{6.6}
Let $g_h$ be the sum of two disjoint tents of width comparable to $h$ and height one at $s_0,t_0$. Let $Z_+,Z_-$ have densities $1\pm\rho L_{2d}$ relative to $\nu_0$, and set $p_\pm=a_0+b_1RZ_\pm g_h$, with $R$ independent and $\Prb(R=1)=\varepsilon=c_*h^{k\beta}$. The same calculation as~\eqref{eq:rare-regularity} places both laws in the fixed class. Moments of $Z_\pm$ through degree $2d-1$ agree. Their degree-$2d$ difference is $2\rho\tau_{2d}>0$. Thus the means agree and
\[
 |C_+(s_0,t_0)-C_-(s_0,t_0)|=2\rho\tau_{2d}b_1^{2d}\varepsilon.
\]
Every center must lie in the two-bump union for a full-degree response difference, so the time volume is $O(h^J)$. Uniform response-cell positivity yields $\KL(\mathbb P_+,\mathbb P_-)\le C\varepsilon^2h^J$. Choose $h\asymp n^{-1/(2k\beta+J)}$ and use the two-point testing inequality. The pointwise risk is at least $cn^{-2k\beta/(2k\beta+J)}$. This proof also applies to $D_d$ because the means agree.
\subsection{The uniformly H\"older submodel}\proofanchor{6.7}
Define
\[
 f_\theta(t)=1+\kappa h^\beta\sum_{l=1}^{M/2}\theta_l(g_{2l-1}(t)-g_{2l}(t)),\qquad
 p_\theta(t)=a_0+b_0Z f_\theta(t).
\]
The tents and disjoint supports imply $|f_\theta(t)-f_\theta(s)|\le C\kappa|t-s|^\beta$ uniformly in $h,\theta$: for $|t-s|\le h$ use $h^{\beta-1}|t-s|\le|t-s|^\beta$, and otherwise bounded amplitude suffices. Select $b_0,\kappa$ so the paths lie in the given moment ball and remain uniformly interior. The variable $p_\theta^d$ has two possible trajectories, so its covariance is $w_\theta\otimes w_\theta$, with
\[
 w_\theta(t)=\tfrac12\{(a_0+b_0f_\theta(t))^d-(a_0-b_0f_\theta(t))^d\}.
\]
As a function of $f$ in a neighborhood of one, $w$ is positive with derivative bounded above and below by positive constants. Sign changes swap the two tents in a pair, so $\int w_\theta$ and $\norm w_\theta$ are independent of $\theta$. It follows that
\[
 \norm{P_\theta-P_{\theta'}}_{\HS}^2\ge c h^{2\beta+1}d_{\rm Ham}(\theta,\theta').
\]
Indeed for equal-norm positive vectors $w,v$, the exact rank-one formula is $2[1-(\inner wv/\norm w^2)^2]$, bounded below by $\norm{w-v}^2/\norm w^2$ because $\inner wv\ge0$.

For the KL upper bound only, disclose $Z$. Given $Z$, independent interior Bernoulli probabilities have KL bounded by a constant times the sum of their squared differences. Integrate each center separately; a one-bit change is supported on two cells and has amplitude $O(h^\beta)$, so KL is at most $Ch^{2\beta+1}$ for every fixed replication vector. Data processing gives the same upper bound in the original experiment. Taking $h\asymp n^{-1/(2\beta+1)}$ and repeating the bit argument proves the projection lower bound $cn^{-2\beta/(2\beta+1)}$.

For the point target use a single bump at $s_0$ disjoint from $t_0$. The derivative of $w(s_0)w(t_0)$ with respect to the perturbation at $s_0$ is nonzero, while the disclosed-$Z$ KL is $Ch^{2\beta+1}$. The target difference is of order $h^\beta$, giving the same pointwise lower rate. The derivative for $D_d$ is positive as well: condition on $Z$ and differentiate the two products; with $a_0>b_0>0$ their difference is strictly positive. Combining the larger of the rare and smooth lower bounds yields exactly the exponents $\alpha_0,\alpha_1$ in the manuscript.

\section{Arbitrary fixed rank and partial replication}\proofanchor{7}\label{sec:rank}
This section gives the fixed-rank embedding explicitly, including the degree argument for a general replication vector. Choose $r$ disjoint fixed-length intervals with smooth taper functions $\chi_l$, each supported in its interval and equal to one on a smaller interval of length $\ell_0>0$. Use translated copies of the same taper. Let the $Z_l$ be independent Rademacher variables and put
\[
 p(t)=a_0+b_0\sum_{l=1}^rZ_l\chi_l(t)+b_1R\sum_{j=1}^MW_jg_j(t).
\]
All rare cells are contained in the plateau of the first interval, with $h=\ell_0/M$ and disjoint tents. The variables $R,V,(W_j)$ are independent of all $Z_l$. At any time there is at most one taper and one rare bump. Taking $b_0,b_1$ small ensures an interior range.

The baseline increment is bounded by $Cb_0|t-s|^\beta$, since the tapers have fixed Lipschitz constants. The rare term obeys~\eqref{eq:rare-regularity}. The inequality $|x+y|^k\le2^{k-1}(|x|^k+|y|^k)$ allows separate allocation of the fixed $L_k$ budget. No regularity constant grows with $M$ or $n$.

At times in different intervals, the random variables determining $p(t)$ are independent. Outside all intervals $p$ is deterministic. Therefore the covariance of $p^d$ is an exact orthogonal direct sum. At $\varepsilon=0$, each block is $w_l\otimes w_l$, where
\[
 w_l(t)=\tfrac12\{(a_0+b_0\chi_l(t))^d-(a_0-b_0\chi_l(t))^d\},
 \qquad \lambda_*:=\norm{w_l}_2^2>0.
\]
The same $\lambda_*$ holds for all intervals. Only the first block is perturbed, by $O(\varepsilon)$ in operator norm. The $r$th eigenvalue remains at least $\lambda_*-C\varepsilon$ and the $(r+1)$st is at most $C\varepsilon$. For small $\varepsilon$, the boundary gap is at least $\lambda_*/2$. Thus any fixed $\delta\le\lambda_*/2$ is allowed. The leading projection is the sum of $r-1$ unchanged rank-one projections and the first block's leading projection. Ties within this cluster do not matter.

On the plateau the normalized baseline eigenfunction $e_*=w_1/\sqrt{\lambda_*}$ has a constant positive value, denoted $e_{\mathrm{pl}}$. Formula~\eqref{eq:cov-identity} remains valid on this interval. Its difference applied to $e_*$ is
\[
 (C_\theta-C_{\theta'})e_*
 =K_d\varepsilon e_{\mathrm{pl}}\xi I_d(\ell_0-2h)\Delta f.
\]
Since $\int\Delta f=0$ on the plateau, $\Delta f\perp e_*$. The norm and resolvent estimates in Section~\ref{sec:resolvent} apply with $\lambda_*$ in place of $\lambda_0$. For $M\ge4$, $\ell_0-2h\ge\ell_0/2$, so all-pairs projection separation is still $c\varepsilon^2h d_{\rm Ham}$.

For the minimax calculation take exactly $2d$ trials. Fix any observed time vector and expand its full response probability. If even one measurement factor is taken in another interval, or outside the rare cells, the total degree in rare heights is less than $2d$. A parameter-dependent term requires two rare cells each with height degree at least $d$, so it is absent. Random baseline factors in the first plateau do not change this requirement: choosing one instead of a height factor also reduces the available height degree. Factors in other intervals integrate against independent baseline variables and cannot create the missing degree. Thus the entire difference still requires all $2d$ factors in rare cells, with degree allocation $d+d$. For a one-bit change and a group of $a$ centers, the first group has volume $O(h^a)$; the second group has volume $O(Mh^b)=O(h^{b-1})$ because $Mh=\ell_0$ is fixed. Finite summation over allocations gives precisely $C\varepsilon^2h^{J-1}$, with constants depending on the fixed intervals and replication vector. This proves the required partial-replication KL bound, not only its all-distinct-time special case.

The smooth submodel is embedded by changing the first taper on its plateau to $1+\kappa h^\beta\sum_l\theta_l(g_{2l-1}-g_{2l})$. It uses only $Z_1$ there; the other interval variables remain independent. Norms and the first block's positive eigenvalue remain bounded and invariant under paired swaps. The disclosed-baseline-sign KL remains $Ch^{2\beta+1}$. The same testing reduction gives the smooth exponent for arbitrary fixed $r$. Holding the cells and amplitudes fixed gives the nonidentification embedding as well. Smooth tapers are used only for the moment--H\"older class, not for the pure-jump lower bound.

\section{Adaptive comparison in a Hilbert space}\proofanchor{8}\label{sec:adaptive}
\subsection{A simultaneous median-of-means bound}\proofanchor{8.1}
Let $\mathcal F$ be a finite family of candidate sets and let $\mathcal H$ contain its members and all distinct pairwise intersections. If $N_F=|\mathcal F|$, then $N_H=|\mathcal H|\le N_F+N_F(N_F+1)/2$. For each $\Lambda\in\mathcal H$, suppose $Z_{i,\Lambda}$ are iid Hilbert-space observations with mean $\theta_\Lambda$ and second centered moment at most the known $V(\Lambda)$. In the application, these observations are the linear response kernels, their directional actions, or their mean counterparts.

Choose an odd $B\ge(32/9)\log(N_H/\zeta)$ and suppose $N\ge2B$. Split the subjects into $B$ disjoint blocks of size $b_N=\lfloor N/B\rfloor$, discarding unused subjects. Let $W_{l,\Lambda}$ be each block mean. Among the $B$ means, choose one with smallest $((B+1)/2)$th nearest-neighbor distance, counting self-distance zero. Ties follow a fixed ordering. Set $\widehat\theta_\Lambda$ equal to the selected mean.

\begin{lemma}[Simultaneous medoid concentration]\label{lem:mom}
With probability at least $1-\zeta$, for all $\Lambda\in\mathcal H$,
\[
 \norm{\widehat\theta_\Lambda-\theta_\Lambda}\le
 R_\Lambda:=3\sqrt{8V(\Lambda)/b_N}.
\]
\end{lemma}
\begin{proof}
Each block mean has mean squared error at most $V(\Lambda)/b_N$. Markov's inequality gives probability at most $1/8$ of exceeding $\epsilon_\Lambda=\sqrt{8V(\Lambda)/b_N}$. The bad-block indicators are independent because the subject blocks are disjoint. Hoeffding's inequality bounds the probability that at least half are bad by $\exp(-9B/32)$. If more than half are good, a good point has median distance at most $2\epsilon_\Lambda$. The selected point therefore has more than half the points within that distance, including a good point. Its distance from the mean is at most $3\epsilon_\Lambda$. A union bound over $N_H$ sets proves the result. Independence across candidate sets is not used; independence across subject blocks is used explicitly.
\end{proof}

\subsection{The nonnested oracle inequality}\proofanchor{8.2}
Assume $V(\Lambda\cap\Gamma)\le V(\Gamma)$. Define $A_\Lambda$ and $\widehat\Lambda$ as in the \mainlink{manuscript}. Put $b_\Lambda=\norm{\theta_\Lambda-\theta}$ and $b_\Lambda^*=\max_\Gamma\norm{\theta_{\Lambda\cap\Gamma}-\theta_\Gamma}$. On the event of Lemma~\ref{lem:mom}, $A_\Lambda\le b_\Lambda^*$, by monotonicity of $R$ and two triangle inequalities. For any fixed $\Lambda$, use the same estimated intersection in both comparisons to obtain
\begin{align*}
 \norm{\widehat\theta_{\widehat\Lambda}-\widehat\theta_\Lambda}
 &\le A_{\widehat\Lambda}+2R_\Lambda+A_\Lambda+2R_{\widehat\Lambda}\\
 &\le2A_\Lambda+4R_\Lambda.
\end{align*}
Adding $b_\Lambda+R_\Lambda$ gives
\begin{equation}\label{eq:oracle}
 \norm{\widehat\theta_{\widehat\Lambda}-\theta}
 \le\inf_{\Lambda\in\mathcal F}\{b_\Lambda+2b_\Lambda^*+5R_\Lambda\}.
\end{equation}
For detail cutoffs let $\mathcal B_\Lambda=B_\Lambda$ from~\eqref{eq:bias} for scalar and kernel targets (with the corresponding $w$-coordinate tail for means), and $\mathcal B_\Lambda=\sqrt r B_\Lambda$ for the action. The expansion for $\theta_\Gamma-\theta_{\Lambda\cap\Gamma}$ sums only over $\Gamma\setminus\Lambda$. Keeping the same orientation even after intersection, its norm and $b_\Lambda$ are at most $\mathcal B_\Lambda$. Positive summands in each variance envelope give $R_{\Lambda\cap\Gamma}\le R_\Gamma$. Thus $\inf_\Lambda(3\mathcal B_\Lambda+5R_\Lambda)$ bounds the error without any nesting assumption.

After selection, project onto a known closed convex set containing the target. A ball of radius $R_0$ gives, for $q=2,4$,
\begin{equation}\label{eq:oracle-moment}
 \E\norm{\widehat\theta-\theta}^q
 \le\left[\inf_\Lambda(3\mathcal B_\Lambda+5R_\Lambda)\right]^q+(2R_0)^q\zeta.
\end{equation}
For a scalar moment use $[0,1]$; for a moment kernel use the symmetric Hilbert--Schmidt unit ball; for $DU$ use the radius-$\sqrt r$ ball; for a mean function use pointwise clipping to $[0,1]$. Nonlinear clipping is not applied to candidates during comparison.

\subsection{A grid over continuous regularity parameters}\proofanchor{8.3}
Take mesh at most $t_n^{-1}$ on $[\beta_{\min},1]\times[1,J]$, include the endpoints, and let the threshold $T$ range over the integers $0,\ldots,2t_n$. All candidate sets have $\max\ell_j\le t_n/\beta_{\min}$. On this range,
\[
 |S_{k'}(\ell)-S_k(\ell)|\le\norm\ell_\infty |k'-k|,
 \qquad S_k(\ell)\le J\norm\ell_\infty.
\]
Thus for nearest grid parameters,
\[
 |2\beta'S_{k'}(\ell)-2\beta S_k(\ell)|\le C(J,\beta_{\min}).
\]
Writing $\Lambda_{\beta,k}(T)$ for the cutoff at the given variance cost, choose an integer $\Delta_{\rm grid}$ larger than the last bound. For $\Delta_{\rm grid}\le T\le2t_n-\Delta_{\rm grid}$, the same coordinate bound holds for both true cutoffs, since $S_k\ge\|\ell\|_\infty$. Hence $\Lambda_{\beta,k}(T-\Delta_{\rm grid})\subseteq\Lambda_{\beta^\prime,k^\prime}(T)\subseteq\Lambda_{\beta,k}(T+\Delta_{\rm grid})$. To bound its variance use the larger set, and to bound its omitted bias use the smaller. This uses the true fixed parameter constants only, even if the nearest grid point crosses a critical $k$.

There are $N_F=O(t_n^3)$ candidates. With $\zeta=n^{-4}$, $B=O(\log n)$ and $b_N\asymp n/\log n$. At the true parameters choose the threshold balancing bias and variance with effective sample size $b_N$. The required threshold is $\log_2 b_N+H_\nu\log_2\log_2(b_N+2)+O(1)$, plus a constant shift depending on the fixed radius and grid approximation. For sufficiently large $n$ it is among $0,\ldots,2t_n$. Equations~\eqref{eq:oracle}--\eqref{eq:oracle-moment} and the cone bounds yield
\[
 n^{-\alpha_\nu}(\log n)^{\alpha_\nu+H_\nu(2-\alpha_\nu)}+O(n^{-4}).
\]
The unknown radius is used only in the proof, not in selecting candidates or penalties. The threshold for ``sufficiently large'' depends on it. For $k>J$, Lyapunov gives the $k=J$ condition with a fixed radius and the same claimed exponents. The lower bound $\beta_{\min}$ is part of the construction.

For the two-center directional estimate, use nested rectangles $Q_L\otimes Q_L$. Intersections are the coarser rectangles. For a fixed oracle candidate $\Lambda$ of width $h$, comparison with a coarser $\Gamma$ has zero bias since $\Lambda\cap\Gamma=\Gamma$; for a finer $\Gamma$, both approximation errors are at most $Ch^\beta$. The variance envelope is $r2^L$. Taking $\mathcal B_\Lambda=2Ch^\beta$ in~\eqref{eq:oracle-moment} controls both biases. The same selector gives $(n/\log n)^{-2\beta/(2\beta+1)}$.

\subsection{Adaptive pilot, fine action and centering}\proofanchor{8.4}
Use three independent subject splits for the pilot moment, the mean and the fine directional moment. After selection project the pilot moment onto the symmetric Hilbert--Schmidt unit ball before centering, as in S5.2. The mean is selected in the scalar space for point targets and in $\mathbb L$ for projection targets. Let $\mathcal E_D,\mathcal E_\mu$ be the simultaneous oracle events for the pilot moment and mean, each of probability at least $1-\zeta$. On their intersection the deterministic bounds yield
\[
 \norm{\widetilde C-C}_{\op}\le\norm{\widetilde D-D}_{\HS}
       +2\norm{\widehat\mu-\mu}_2\le a_n+2b_n\longrightarrow0.
\]
For each fixed class there is $n_0$ such that $a_n+2b_n<\eta$, the threshold of Lemma~\ref{lem:graph}, for all $n\ge n_0$. Hence
\begin{equation}\label{eq:pilot-event}
 \Prb(e>\eta)\le\Prb(\mathcal E_D^c)+\Prb(\mathcal E_\mu^c)\le2\zeta.
\end{equation}
Separately,~\eqref{eq:oracle-moment} with $q=4$ gives $\E e^4\lesssim n^{-2\alpha_0}\operatorname{polylog}(n)+O(n^{-4})$.

Conditional on the pilot and mean, the columns $U$ are orthonormal and independent of the fine split. Equations~\eqref{eq:variance1} and~\eqref{eq:oracle} therefore apply conditionally with the same constants. Select and project the fine estimate $z$ of $DU$, and set $z_C=z-\widehat\mu(\widehat\mu^*U)$. Its additional error is bounded by~\eqref{eq:centering}. Lemma~\ref{lem:graph}, the bounded loss $2r$ on bad events, and $2\alpha_0>\alpha_1$ yield the claimed adaptive projection rate. The known-regularity mean fourth moment in Section~\ref{sec:pilot} uses an ordinary average. Here the clipped mean instead uses~\eqref{eq:oracle-moment} with $q=4$; its exponent $2\alpha_\mu\ge2\alpha_0$ suffices without independence between the centered pilot and its mean. For $w=1$, $J>2$ and $k>J-1$, both the fine and mean squared errors are $O(b_N^{-\alpha_1})$, while the pilot fourth moment and $2r\Prb(e>\eta)$ are of smaller order. For point centering the two scalar selections may share subjects: the squared product error is at most twice the sum of their squared errors. Mean rates are no slower by the explicit comparisons in Section~\ref{sec:pilot}. Internal multiplicities do not affect any inverse: only the boundary gap enters. This completes the three main theorems.

\section{Expected jump activity}\proofanchor{9}\label{sec:jump-proof}
For a path in $\mathcal J(\kappa_J)$ and $s<t$, $|p(t)-p(s)|^k\le\ind\{N_p((s,t])\ge1\}$. Taking expectations proves the increment bound $\E|p(t)-p(s)|^k\le\kappa_J(t-s)$ for every $k\ge1$. In particular use $k=1,\beta=1$ for upper bounds. For point estimation $J\ge2$ is always in the weak regime. For projection estimation $J>2$ is weak and $J=2$ uses the rectangle. The stated log-free upper rates follow.

For the projection lower bound, partition the unit interval into $M$ even cells of width $h=1/M$. In each cell choose a start $S_j$ uniformly in its first quarter and an end $E_j$ uniformly in its last quarter, independently across cells and of all heights and activation variables. Put $G_j(t)=\ind\{S_j\le t<E_j\}$. Use the Legendre heights from Section~\ref{sec:lower}, and
\[
 p_\theta(t)=a_0+b_0Z+b_1R\sum_jW_jG_j(t),\qquad \Prb(R=1)=c_*h.
\]
There are at most $2M$ jumps on an active path, and none otherwise. At any time the sum of endpoint densities is at most $4/h$, so $\E N_p(I)\le4c_*|I|$. Taking $c_*\le\kappa_J/4$ places every member in the same expected-activity class. Activity conditional on activation need not be uniformly bounded.

The joint endpoint law is the same at every hypercube vertex and may be disclosed only to upper bound KL. Conditional on endpoints, the same exact height-degree argument as~\eqref{eq:response-diff} applies, with indicators in place of bumps. Integrate out $R$ first. Positivity of binary response probabilities remains uniform; one-bit KL is at most $C\varepsilon^2h^{J-1}$. Disclosure of endpoints and subsequent data processing justify this bound for the original experiment. Disclosing $R$ instead would not yield this bound and is not done.

Let $q_j(t)=\E G_j(t)$. It is trapezoidal, with
\[
 \int q_j=3h/4,\qquad \int q_j^2=2h/3.
\]
The first identity is the central area $h/2$ plus two triangular areas $h/8$; the second is $h/2+2(h/12)$. For different cells endpoints are independent. For the same cell the height marginal is common. Thus the covariance identity~\eqref{eq:cov-identity} holds with these $q_j$. Directly,
\[
 (C_\theta-C_{\theta'})\ind
   =K_d\varepsilon(3\xi/4)(1-2h)\Delta f,\qquad
 \norm{\Delta f}_2^2=(16/3)\omega^2hd_{\rm Ham}(\theta,\theta').
\]
The baseline, resolvent estimate and fixed gap are unchanged. Taking $h\asymp n^{-1/(J+1)}$ with $\varepsilon=c_*h$ proves the rank-one projection lower risk $cn^{-2/(J+1)}$.

For a fixed-point lower bound use two cells of width $h$, with the targets inside their central plateaus, random endpoints as above, and a single height with densities $1\pm\rho L_{2d}$. Put $p=a_0+b_1RZ(G_s+G_t)$ and $\varepsilon=c_*h$. The endpoint density sum is bounded by $C/h$, so choose $c_*$ for the same activity class. At the target points $G_s(s_0)=G_t(t_0)=1$ surely. The mean is common and the covariance difference is a positive constant times $\varepsilon$. All $J$ centers must be in the two supports for a response difference, giving KL $C\varepsilon^2h^J$. Take $h\asymp n^{-1/(J+2)}$ and apply the two-point argument. This completes the jump corollary. No smooth taper is invoked here and no rank-$r$ pure-jump lower bound is asserted.

\section{Scope of distribution-valued transfer}\proofanchor{10}
Suppose $h(P)=\int H\,dP^{\otimes d_{\mathrm{eff}}}$ has a bounded kernel representation of minimal degree $d_{\mathrm{eff}}$. If independent draws from $P(t)$ are available at a center, the kernel evaluated on distinct draws is conditionally unbiased and bounded. Mixed differences are bounded by products of total variation increments, so a moment condition in total variation supplies the upper-bound argument of Section~\ref{sec:mixed}. For a kernel bounded by $K$, its two-group product has bound $K^2$ and the directional variance envelope acquires factor $K^4$. The input moment at the allocated coordinates integrates a product of two feature kernels against independent draws conditionally on the path. Replacing each time argument by a detail creates one signed difference of product measures per positive level. Taking total variation gives the same top-$k$ budget, up to constants. Thus orientation, comparison on intersections, and the smaller-group mean bound transfer. Use balls of the corresponding scaled radii, and clip the mean to $[-K,K]$. When multiple arguments are drawn at the same center, use the corresponding product measure; replacing one measure factor at a time gives a fixed multiplicity constant.

For lower transfer, choose fixed $Q_0,Q_1$ and a mixture line $P_p=(1-p)Q_0+pQ_1$. Observations from this line are obtained from latent Bernoulli labels by the known kernel that draws from $Q_0$ or $Q_1$. Hence this experiment is no more informative than the binary-label experiment. The functional $g(p)=h(P_p)$ must have degree exactly $d_{\mathrm{eff}}$ and nonzero leading coefficient. The degree-matching argument then survives, with that coefficient multiplying the highest-order term. A baseline with nonzero variance and the required gap, and membership in the prescribed process ball, must also be verified. Absent these conditions a matching claim does not follow. For instance a kernel with $d$ arguments may represent a linear functional, and even a genuinely nonlinear functional may have lower degree along a particular mixture line. This paragraph records a conditional transfer argument, not a theorem for all distribution-valued functionals.
\section{Independent missing visits}\proofanchor{11}
Let $X_i$ denote a complete subject record and $Q$ the fixed law of its mask. Given $X_i$, sample $R_i$ from $Q$, retain the mask and delete the time and responses of each unrecorded visit. This kernel $K_Q$ is common to all latent laws. Equality of complete laws implies equality after masking. Conversely, since $Q(\mathbf 1)=\pi>0$, conditioning the masked law on $R_i=\mathbf 1$ returns the full law. This proves equivalence for identification of each target. Any test based on $n$ masked records can be simulated from $n$ full records using $K_Q^{\otimes n}$. In particular all testing bounds used in the two-point and hypercube reductions continue to hold for masked observations.

Conditional on the masks, the $M=\sum_i\ind\{R_i=\mathbf 1\}$ complete records in subject order are independent with the original law. Run the original estimator with sample size $M$, recomputing all splits, cutoffs and adaptive comparison sets at that size. For an insufficient split use zero for the scalar target or a fixed rank-$r$ projector. Clip the scalar estimate to $[-1,1]$, which contains $C_d(s_0,t_0)$, so its squared loss is at most four. The squared Hilbert--Schmidt distance between two rank-$r$ orthogonal projections is at most $2r$. These bounds apply also on the bad event, without having to know $\pi$ to run the procedure. Since $M$ is binomial with parameters $n,\pi$, $\Prb(M<n\pi/2)\le\exp(-n\pi/8)$. On its complement $n\pi/2\le M\le n$. For any established upper bound $C M^{-\alpha}(\log M)^b$ with $b\ge0$, this gives a bound of $C(2/\pi)^\alpha n^{-\alpha}(\log n)^b$ for sufficiently large $n$. The complementary contribution is at most $\max(4,2r)\exp(-n\pi/8)$. The argument applies to each fixed class under the same rank, gap and adaptation assumptions as the original result. It uses the fixed law $Q$ independent of the full record, with fixed $\pi>0$.
Fixed $\pi>0$ is sufficient for this transfer. No conclusion is asserted for general mask laws with $\pi=0$.

%% file: preprint.bbl
\begin{thebibliography}{99}
\bibitem[Belhakem et al.(2025)]{belhakem}
Belhakem, R., Picard, F., Rivoirard, V. and Roche, A. (2025). Minimax estimation of functional principal components from noisy discretized functional data. \textit{Scand. J. Statist.} \textbf{52}, 38--80. \href{https://doi.org/10.1111/sjos.12719}{doi:10.1111/sjos.12719}.
\bibitem[Brown and Low(1996)]{brownlow1996}
Brown, L. D. and Low, M. G. (1996). A constrained risk inequality with applications to nonparametric functional estimation. \textit{Ann. Statist.} \textbf{24}, 2524--2535.
\bibitem[Buckley et al.(2021)]{buckley}
Buckley, H. L., Day, N. J., Case, B. S. and Lear, G. (2021). Measuring change in biological communities: multivariate analysis approaches for temporal datasets with low sample size. \textit{PeerJ} \textbf{9}, e11096. \href{https://doi.org/10.7717/peerj.11096}{doi:10.7717/peerj.11096}.
\bibitem[Cai, Li and Yuan(2026)]{cly2026}
Cai, T. T., Li, Y. and Yuan, M. (2026). Minimax and adaptive covariance function estimation in functional data analysis. \textit{Statist. Sinica}, accepted author version, SS-2026-0082. \href{https://doi.org/10.5705/ss.202026.0082}{doi:10.5705/ss.202026.0082}.
\bibitem[Goldenshluger and Lepski(2011)]{gl2011}
Goldenshluger, A. and Lepski, O. (2011). Bandwidth selection in kernel density estimation: Oracle inequalities and adaptive minimax optimality. \textit{Ann. Statist.} \textbf{39}, 1608--1632.
\bibitem[Golovkine, Klutchnikoff and Patilea(2024)]{gkp2024}
Golovkine, S., Klutchnikoff, N. and Patilea, V. (2024). Adaptive estimation of irregular mean and covariance functions. Author manuscript dated June 11, Theorem~3, pp.~14--15. \href{https://arxiv.org/abs/2108.06507v3}{arXiv:2108.06507v3}.
\bibitem[Golovkine, Klutchnikoff and Patilea(2025)]{gkp2025}
Golovkine, S., Klutchnikoff, N. and Patilea, V. (2025). Adaptive estimation of irregular mean and covariance functions. \textit{Bernoulli} \textbf{31}, 1032--1057. \href{https://doi.org/10.3150/24-BEJ1759}{doi:10.3150/24-BEJ1759}.
\bibitem[Gotelli et al.(2010)]{gotelli}
Gotelli, N. J., Dorazio, R. M., Ellison, A. M. and Grossman, G. D. (2010). Detecting temporal trends in species assemblages with bootstrapping procedures and hierarchical models. \textit{Philos. Trans. R. Soc. B} \textbf{365}, 3621--3631. \href{https://doi.org/10.1098/rstb.2010.0262}{doi:10.1098/rstb.2010.0262}.
\bibitem[Hall, M\"uller and Wang(2006)]{hall2006}
Hall, P., M\"uller, H.-G. and Wang, J.-L. (2006). Properties of principal component methods for functional and longitudinal data analysis. \textit{Ann. Statist.} \textbf{34}, 1493--1517.
\bibitem[Hall, M\"uller and Yao(2008)]{hmy}
Hall, P., M\"uller, H.-G. and Yao, F. (2008). Modelling sparse generalized longitudinal observations with latent Gaussian processes. \textit{J. R. Stat. Soc. Ser. B} \textbf{70}, 703--723.
\bibitem[Hsu and Sabato(2016)]{hs2016}
Hsu, D. and Sabato, S. (2016). \href{https://jmlr.org/papers/v17/14-273.html}{Loss minimization and parameter estimation with heavy tails}. \textit{J. Mach. Learn. Res.} \textbf{17}(18), 1--40.
\bibitem[Lepski{\u\i}(1990)]{lepski}
Lepski{\u\i}, O. V. (1990). A problem of adaptive estimation in Gaussian white noise. \textit{Teor. Veroyatnost. i Primenen.} \textbf{35}, 459--470.
\bibitem[Minsker(2015)]{minsker2015}
Minsker, S. (2015). Geometric median and robust estimation in Banach spaces. \textit{Bernoulli} \textbf{21}, 2308--2335.
\bibitem[Shirota(2026)]{supplement}
Shirota, S. (2026). Supplement to ``Replication design, identification and minimax estimation of nonlinear latent covariance.'' Accompanying supplementary material.
\bibitem[Vinayak et al.(2019)]{vinayak2019}
Vinayak, R. K., Kong, W., Valiant, G. and Kakade, S. (2019). Maximum likelihood estimation for learning populations of parameters. \textit{Proc. Mach. Learn. Res.} \textbf{97}, 6448--6457.
\bibitem[Wang, Patilea and Klutchnikoff(2025)]{wpk2025}
Wang, S. G. W., Patilea, V. and Klutchnikoff, N. (2025). Adaptive functional principal components analysis. \textit{J. R. Stat. Soc. Ser. B Stat. Methodol.} \textbf{87}, 603--631. \href{https://doi.org/10.1093/jrsssb/qkae106}{doi:10.1093/jrsssb/qkae106}.
\bibitem[Wu, M\"uller and Zhang(2013)]{wmz}
Wu, S., M\"uller, H.-G. and Zhang, Z. (2013). Functional data analysis for point processes with rare events. \textit{Statist. Sinica} \textbf{23}, 1--23.
\bibitem[Zhou and M\"uller(2026)]{zm}
Zhou, H. and M\"uller, H.-G. (2026). Functional principal component analysis for distribution-valued processes. \textit{J. R. Stat. Soc. Ser. B}, advance publication. \href{https://doi.org/10.1093/jrsssb/qkag144}{doi:10.1093/jrsssb/qkag144}.
\bibitem[Zhou, Wei and Yao(2025)]{zhou2025}
Zhou, H., Wei, D. and Yao, F. (2025). Theory of functional principal component analysis for discretely observed data. \textit{Ann. Statist.} \textbf{53}, 2103--2127. \href{https://doi.org/10.1214/25-AOS2531}{doi:10.1214/25-AOS2531}.
\end{thebibliography}
